\documentclass[a4paper,11pt]{amsart}

\usepackage{graphicx,array,booktabs,amsmath,amssymb,amsfonts,mathtools,cases,varwidth}
\usepackage{bm}
\usepackage[mathstyleoff]{breqn}

\usepackage[top=1in,bottom=1in,left=1.25in,right=1.25in]{geometry}

\usepackage[all]{xy}
\usepackage{array}
\usepackage{amsthm}
\usepackage{tikz-cd}
\usepackage{multirow}
\usepackage{quiver}

\usepackage{dynkin-diagrams}
\usepackage{calligra}
\usepackage{amscd}
\usepackage{tikz}
\usepackage{mathrsfs}
\usepackage{enumerate}
\usepackage{enumitem}
\usepackage[colorlinks=true,linkcolor=blue,
            urlcolor=blue,
            citecolor=blue]{hyperref}

\newcommand{\Z}{\mathbb Z}
\newcommand{\Q}{\mathbb Q}

\newcommand{\N}{\mathcal N}
\newcommand{\F}{\mathbb F}

\newcommand{\E}{\mathcal E}

\newcommand{\dashr}{\dashrightarrow}

\begingroup\lccode`~=`& \lowercase{\endgroup
	\newcommand{\spmat}[1]{%
		\left(
		\let~=&
		\begin{smallmatrix}#1\end{smallmatrix}
		\right)
}}
\DeclareMathOperator{\AffPerf}{AffPerf}

\DeclareMathOperator{\ad}{ad}

\DeclareMathOperator{\pr}{pr}

\DeclareMathOperator{\X}{X}

\DeclareMathOperator{\alg}{alg}

\DeclareMathOperator{\ab}{ab}
\DeclareMathOperator{\pe}{\mathfrak{p}}
\DeclareMathOperator{\q}{\mathfrak{q}}

\DeclareMathOperator{\Spd}{Spd}
\DeclareMathOperator{\Sht}{Sht}

\DeclareMathOperator{\Aut}{Aut}

\DeclareMathOperator{\Hom}{Hom}

\DeclareMathOperator{\Bun}{Bun}

\DeclareMathOperator{\B}{B}

\DeclareMathOperator{\Spec}{Spec}
\DeclareMathOperator{\Bdr}{B_{dR}}
\DeclareMathOperator{\Bpdr}{B_{dR}^+}

\DeclareMathOperator{\Fc}{\mathcal{F}}

\DeclareMathOperator{\Perf}{Perf}

\DeclareMathOperator{\Lie}{Lie}
\DeclareMathOperator{\Spa}{Spa}
\DeclareMathOperator{\Gr}{Gr}

\DeclareMathOperator{\Gal}{Gal}
\DeclareMathOperator{\Av}{Av}

\newtheorem{thm}{Theorem}[section]
\newtheorem{prop}[thm]{Proposition}
\newtheorem*{ithm}{Theorem}
\newtheorem*{iprop}{Proposition}
\newtheorem{lem}[thm]{Lemma}

\theoremstyle{definition}
\newtheorem{defn}[thm]{Definition}
\newtheorem{rmk}[thm]{Remark}

\def\e{\epsilon}

\renewenvironment{proof}{{\noindent \textit{\textbf{Proof.}}}\ }{\hfill $\square$\par}

\title[Fargues-Rapoport Conjecture for general p-adic period domains]{Fargues-Rapoport conjecture for general p-adic period domains in the non-basic case
}
\author{Junwei Wu}
\date{}
\address{Academy of Mathematics and Systems Science, Chinese Academy of Sciences, No. 55, Zhongguancun East Road, Beijing 100190, China} 
\email{wujunwei@amss.ac.cn}

\begin{document}

\begin{abstract}
   We prove the Fargues-Rapoport conjecture for $p$-adic period domains in the non-basic case for general Hodge cocharacters. More precisely, we give a group theoretical criterion for the cases when the admissible locus and weakly admissible locus coincide. This generalizes Chen's result \cite[Theorem 4.1]{Ch}.
\end{abstract}
\maketitle
\tableofcontents
\section*{Introduction}

Fix a prime number $p$. Let $F$ be a finite extension of $\Q_p$ and $\breve F$ the
$p$-adic completion of its maximal unramified extension, with
Frobenius automorphism $\sigma$. Let $G$ be a connected reductive group over $F$ and $\{ \mu\}$ a geometric conjugacy class of cocharacters of $G$. Denote by $E$ the reflex field of $\{ \mu\}$. We consider the Schubert cell in the $\Bpdr$-affine Grassmannian
$\Gr_{G,\mu}$ attached to the pair $(G,\{ \mu\})$, which is a locally spatial diamond over $\Spd \breve E$.

 Fix $b\in G(\breve F)$ which satisfies the Kottwitz condition $B(G,\mu)$
(see Definition \ref{def-kottwitz-set}). There are two open subdiamonds of
$\Gr_{G,\mu}$
\[
    \Gr_{G,\mu,b}^{a}
    \subseteq \Gr_{G,\mu,b}^{wa}
    \subseteq \Gr_{G,\mu}.
\]
Here $\Gr_{G,\mu,b}^{a}$ is the admissible locus (also called
the $p$-adic period domain), which is the unique open Newton stratum and $\Gr_{G,\mu,b}^{wa}$ is the weakly admissible locus, which is the semistable locus for the (weak) Harder-Narasimhan stratification on $\Gr_{G,\mu}$ constructed in this generality by Chen and Tong in \cite{CT}. We refer to $\S\S$\ref{subsec-Bdr} and \ref{section-wa} for their respective definitions.

When $\mu$ is minuscule, the Bialynicki-Birula map (cf. \cite[Theorem 3.4.5]{CS}) induces an
isomorphism
\[
    \Gr_{G,\mu} \xrightarrow{\sim} \Fc(G,\mu)^\diamond,
\]
under which the above inclusions are identified with the
inclusions of diamonds associated to the two open adic subspaces
\[
    \Fc(G,\mu,b)^{a}
    \subseteq \Fc(G,\mu,b)^{wa}
    \subseteq \Fc(G,\mu)
\]
of the $p$-adic flag variety $\Fc(G,\mu)$. The systematic study of \(p\)-adic period domains goes back to Rapoport and Zink \cite{RZ}, who constructed the weakly admissible locus using Fontaine's notion of weak admissibility
for filtered isocrystals and conjectured the existence of
the admissible locus. The fact that the two loci have the same classical points follows from the fundamental theorem in $p$-adic Hodge theory by Colmez and Fontaine (cf. \cite[Theorem A]{CF}).
For arbitrary $\mu$, the analogous statement for $\Gr_{G,\mu}$
was established by  Viehmann (cf. \cite[Theorem 5.2]{Vi}) when $b$ is basic and by Chen and Tong (cf. \cite[Theorem~5.10]{CT}) in general. However, they do not
coincide in general. It is therefore natural to ask the following
question.

\medskip
\noindent
\textit{When does the equality
$\Gr_{G,\mu,b}^{a}=\Gr_{G,\mu,b}^{wa}$ hold?}
\medskip

When $\mu$ is minuscule and $[b]\in B(G,\mu)$ is basic,
Fargues and Rapoport conjectured a group-theoretic criterion
for the equality of the two loci. This conjecture was proved
by Chen, Fargues and Shen in \cite[Theorem~6.1]{CFS}.
More precisely, they showed that
\[
    \Fc(G,\mu,b)^{a}=\Fc(G,\mu,b)^{wa}
    \quad\Longleftrightarrow\quad
    (G,\{\mu\}) \text{ is fully Hodge--Newton decomposable}.
\]
Here the fully Hodge-Newton-decomposability condition is purely group theoretic. This notion was first introduced and systematically studied by G\"ortz, He and Nie in their article \cite{GHN}, where they classified all the fully Hodge-Newton decomposable pairs when $\mu$ is minuscule and gave equivalent conditions of fully Hodge-Newton decomposability. The pair $(G, \{\mu\})$ is fully Hodge-Newton decomposable if for any non-basic $[b']$ in the Kottwitz set $B(G,\mu)$, the triple $(G, b',\mu)$ is Hodge-Newton-decomposable. We refer to $\S$\ref{section_HN-decomposable} for the details of these notions.

The Fargues-Rapoport conjecture has since been generalized
in two directions. On the one hand, for basic
$[b]\in B(G,\mu)$, Shen \cite{Sh} extended the above criterion
to arbitrary cocharacters $\mu$. A related result was also obtained by Nguyen and Viehmann \cite{NV}. On the other hand, when $\mu$ is minuscule, Chen \cite{Ch} gave a group-theoretic criterion for the equality of the two loci for arbitrary $[b]\in B(G,\mu)$.

The main result of this article is a common generalization of
the above results to the case where $\mu$ is not necessarily
minuscule and $b$ is not necessarily basic. It is inspired by Chen-Tong's work on (weak) Harder-Narasimhan stratification on $\Bpdr$-affine Grassmannian(cf. \cite{CT}) and Chen's result for minuscule $\mu$ and non-basic $b$ (cf. \cite{Ch}). For simplicity, we assume that $G$ is quasi-split and $[b]\in B(G,\mu)$ in the introduction. There is also a similar description for the more general case(cf. Theorem \ref{theo_main}, Theorem \ref{theo_main_general} in $\S$\ref{section-maintheorem}).
\begin{ithm}[Theorem $\ref{theo_main}$]Suppose $M$ is the standard Levi subgroup of $G$ such that $[b]\in B(M, \mu)$ and $(M, b, \mu)$ is Hodge-Newton-indecomposable. Then the equality $\Gr_{G,\mu, b}^{wa}=\Gr_{G,\mu, b}^{a}$ holds if and only if  $(M,\{\mu\})$ is fully Hodge-Newton-decomposable and $[b]$ is basic in $B(M)$.
\end{ithm}

 Let's recall Chen's strategy first. The proof of Chen's main theorem is based on two key ingredients: Proposition \ref{Prop_preimage_a and wa} and Proposition \ref{Prop_not basic} in the minuscule setting. So our proof of the main theorem will generalize the two key ingredients to the non-minuscule case. Proposition \ref{Prop_preimage_a and wa}  is to reduce the comparison of the two loci to the Hodge–Newton indecomposable case for a suitable Levi subgroup. The main difficulty is to prove the following result.
\begin{iprop}[Proposition \ref{Prop_not basic}]Suppose $(G,b,\mu)$ is Hodge-Newton-indecomposable. If $b$ is not basic, then $\Gr_{G, \mu, b}^a\neq \Gr_{G, \mu, b}^{wa}$.
\end{iprop}

In the minuscule case, Chen's strategy for proving this proposition is as  follows. By the Beauville--Laszlo lemma, the $\Bpdr$-affine Grassmannian admits an action of $\tilde{G}_b (F)$. Consequently, the $p$-adic partial flag variety also inherits this action via the Bialynicki-Birula map. This group action preserves the admissible locus but does not preserve the weakly admissible locus in general. More precisely, she finds some minimal non-basic $[b'] \in B(G)$ and $x\in \Fc(G,\mu,b)^{[b']}(C)$ arising from a Levi subgroup such that $\gamma(x) \in \Fc(G,\mu,b)^{wa}(C)$ for some $\gamma \in \tilde{G}_{b}(F)$(cf. \cite[Proposition 4.5]{Ch}).


We adopt a different approach to the construction of such a point.  A key step is to find a minimal non-basic $[b'] \in B(G)$ such that $\Gr_{G,\mu,b}^{[b']} \ne \emptyset$. For non-basic $[b]$, partial results on the non-emptiness of the Newton strata $\Gr_{G,\mu,b}^{[b']}$ are known in the case where $G=\mathrm{GL}_{n}$ and $\mu$ is minuscule(cf. \cite[Theorem 3.1.12]{Hong}). More precisely, Hong uses a generalization of  \cite[Proposition 4.6]{CT1} to relate this problem to the classification of extensions of vector bundles
on the Fargues-Fontaine curve. Another key point in our construction is the use of dualities of non-basic local shtuka spaces $\Sht(G,b,b',\mu)_{\infty}$ associated with two non-basic elements $[b],[b']$(cf. \cite{Ima}). Our choice of $x\in \Gr_{G,\mu,b}^{[b']}(C)$ relies on these two points and we can find $\gamma \in \tilde{G}_{b}(F)$ such that $\gamma(x) \in \Gr_{G,\mu,b}^{wa}(C)$ from the structure of the automorphism group $\tilde{G}_{b}(F)$.

\bigskip
We briefly describe the structure of this article. In
$\S$\ref{preli}, we review the basic facts about the Kottwitz set and $G$-bundles on the Fargues-Fontaine curve.  We also review the reduction of $G$-bundles and introduce the weakly admissible locus and admissible locus on $\Bpdr$-affine Grassmannian.  In $\S$\ref{section_HN-decomposable}, we review the Hodge-Newton-decomposability condition and prove Proposition \ref{Prop_preimage_a and wa} which is one of the main ingredients for the proof of the main theorems. In $\S$\ref{section-HN-indecomp}, we prove Proposition \ref{Prop_not basic} by finding a point which does not lie in the admissible locus but its $\tilde{G}_{b}(F)$-orbit has a non-empty intersection with the weakly admissible locus. In $\S$\ref{section-maintheorem}, we prove the main theorems \ref{theo_main} and \ref{theo_main_general}.

\section*{Notations}
We use the following notations:
\begin{itemize}
\item $F$ is a finite extension of $\Q_p$ with residue field $\F_q$ and a uniformizer $\pi_F$.
\item $\bar{F}$ is an algebraic closure of $F$ and $\Gamma = \Gal (\bar{F} |F)$.
\item $\breve{F} =\widehat{F^{un}}$ is the completion of the maximal unramified extension with Frobenius $\sigma$.
\item $G$ is a connected reductive group over $F$ and $H$ is a quasi-split inner form of $G$ equipped with an inner twisting $G_{\breve{F}}\xrightarrow{\sim} H_{\breve{F}}$.
\item $A\subseteq T \subseteq B$, where A is a maximal split torus, $T=Z_H (A)$ is the centralizer of $A$ in $H$, and $B$ is a Borel subgroup in $H$.
\item $(X^* (T),\Phi, X_*(T), \Phi^\vee )$ is the absolute root datum with positive roots $\Phi^+$ and simple roots $\Delta $ with respect to the choice of $B$.
\item $W=N_H(T)/T$ is the absolute Weyl group of $T$ in $H$, and $w_0$ is the longest element in $W$.
\item $(X^*(A), \Phi_0,  X_*(A),\Phi_{0}^{\vee})$ is the relative root datum with positive roots $\Phi^+_0$ and simple (reduced) roots $\Delta_0$.
\item If $M$ is a standard Levi subgroup in $H$ we denote by $\Phi_M$
 the corresponding roots showing up in $\Lie\, M$, and by $W_M$ the Weyl group of $M$. If $P$ is the standard parabolic subgroup of $H$ with Levi quotient $M$, sometimes we also write $W_P$ for $W_M$.
\item  If $M$ is a standard Levi subgroup in $H$, we denote by $w_{0,M}$ the longest element of the Weyl group of $M$.
\end{itemize}

\section{Preliminaries}\label{preli}
\subsection{Kottwitz set and \texorpdfstring{$G$}{}-bundles on Fargues-Fontaine curve}

\subsubsection{Kottwitz set}
The Kottwitz set $B(G)$ is equipped with two maps:
\begin{itemize}
    \item The Newton map
    \[ \nu\colon B(G) \rightarrow \N(G) \]
    \[ [b] \mapsto [\nu_{b}], \]
    An element $[b]$ in $B(G)$ is called \emph{basic} if $\nu_b$ is central. When $G$ is quasi-split, there is a natural identification
\[\mathcal{N}(G)\simeq X_*(A)^+_{\Q}.\]
    \item The Kottwitz invariant
    \[ \kappa=\kappa_{G}\colon B(G) \rightarrow \pi_{1}(G)_{\Gamma}, \]
    where $\pi_1(G)$ denotes the algebraic fundamental group of Borovoi.
\end{itemize}

And the map $\B(G) \stackrel{(\nu,\kappa)}{\longrightarrow} \N(G)\times \pi_{1}(G)_\Gamma$ is injective by \cite{Kot2}.

\begin{defn}\label{def-kottwitz-set}\begin{enumerate}
\item Let $[b]\in B(G)$ and $\mu\in X_*(T)^+$, we define the Kottwitz sets
\[\begin{split}B(G, \mu)&:=\{[b]\in B(G)| [\nu_b]\leq \mu^{\diamond}, \kappa_G(b)=\mu^{\sharp}\}\\
 A(G, \mu)&:=\{[b]\in B(G)|[\nu_b]\leq \mu^{\diamond}\} \\
A_{Z}(G,\mu)&:=\{[b]\in B(G)| [\nu_{b}]^{\ad} \le \mu^{\ad,\diamond} \}\end{split}
 \]
here $B(G,\mu), A(G,\mu)$ are  finite subsets in $B(G)$, where \begin{itemize}
\item $\mu^{\diamond}:=\mathrm{Av}_{\Gamma}(\mu)\in \mathcal{N}(G)$ is the Galois average of $\mu$,
\item $\mu^{\sharp}\in \pi_1(G)_{\Gamma}$ is the image of $\mu$ via the natural quotient map $X_{*}(T)\rightarrow \pi_1(G)_{\Gamma}$,
\item the order $\leq$ on $\mathcal{N}(G)$ is the usual order: $\nu_1\leq \nu_2$ if and only if $\nu_2-\nu_1 \in \Q_{\geq 0}\Phi_0^{\vee, +}$.
 \end{itemize}
\item We define a partial order on $B(G)$(cf. \cite[$\S$2.2-2.3]{RR}): For $[b_1], [b_2]\in B(G)$, we say $[b_1]\leq [b_2]$ if $[\nu_{b_1}]\leq [\nu_{b_2}]$ and $\kappa([b_1])=\kappa([b_2 ])$.
\end{enumerate}

\end{defn}

We will also need the following generalized Kottwitz set defined in \cite{CFS}.
\begin{defn}
For $\e\in \pi_1 (G)_\Gamma$ and $\delta\in X_* (A)_\Q^+$ we set
$$
B(G,\e,\delta   ) = \{ [b]\in B(G)\ |\ \kappa_G (b)=\e \text{ and } [\nu_b]\leq \delta\}.
$$
\end{defn}
\begin{rmk}\label{AGmu}\begin{enumerate}\item For the generalized Kottwitz set $B(G, \e, \delta)$, the terms $\e$ and $\delta$ are written in an additive way.
\item
\[\begin{split}B(G, \mu)&=B(G, \mu^{\sharp}, \mu^{\diamond})\\
A(G, \mu)&=\coprod_{\e\in\pi_1(G)_{\Gamma, tor}}B(G, \mu^{\sharp}+\e, \mu^{\diamond}),\end{split}\]
where $\pi_1(G)_{\Gamma, tor}$ denotes the subgroup of torsion elements in $\pi_1(G)_{\Gamma}$.
\item $A_{Z}(G,\mu)$ is the pre-image of $A(G_{\ad},\mu_{\ad})$ via the natural map $B(G)\to B(G_{\ad})$.
\end{enumerate}
\end{rmk}

Before stating the characterization of the generalized Kottwitz set due to \cite[Proposition 4.2]{CFS}, we fix some notations first.

Assume $G$ is quasi-split over $F$. For $\alpha \in \Delta_0$ and $\beta \in \Phi$ such that
$\beta|_{A} = \alpha$, one has $\beta \in \Delta$. We denote by
\[
  \omega_\beta \in \langle \Phi \rangle_{\mathbb{Q}}
\]
the corresponding fundamental weight. For $\alpha \in \Delta_0$, we set
\[
  \tilde{\omega}_\alpha
  = \sum_{\substack{\beta \in \Phi \\
                    \beta|_{A} = \alpha}}
      \omega_\beta
  \in X^*(T)_{\Q}^{\Gamma}
  = X^*(\boldsymbol{A})_{\mathbb{Q}}.
\]

This satisfies the following property: for $\gamma \in \Delta$ we have
\[
  \langle (\gamma^\vee)^\diamond, \tilde{\omega}_\alpha \rangle
  =
  \begin{cases}
    0, & \text{if } \gamma|_{A} \neq \alpha, \\
    1, & \text{otherwise}
  \end{cases}
\]
where $(\gamma^\vee)^\diamond \in \langle \Phi_0^\vee \rangle_{\Q}$
is the Galois average of $\gamma^\vee$. Then we have the following result.

\begin{prop}[{\cite[Proposition 4.2]{CFS}}]\label{prop-char-genralise-kottwitzset}
Let $\delta =\e $ in $\pi_{1}(G)_{\Gamma, \Q}$. If $\e = \mu^\sharp$ then, as a subset of $\N(G)$,
$B(G,\epsilon,\delta)$ is the set of
$v \in X_*(A)_{\Q}^+$ satisfying
\begin{itemize}
    \item $\delta - v \in \langle \Phi_0^\vee \rangle_{\Q}$,
    \item $\forall \alpha \in \Delta_0$ s.t.\
    $\langle v,\alpha \rangle \neq 0$,
    $\langle \delta - v,\tilde{\omega}_\alpha \rangle \geq 0$
    and
    $\langle \mu^\diamond - v,\tilde{\omega}_\alpha \rangle
    \in \Z$.
\end{itemize}
\end{prop}

\subsubsection{Averages of coweights}
Let $M$ be a standard Levi subgroup of $G$ over $F$ such that $T\subset M$. Let $v\in X_{*}(T)_{\Q}$. Following \cite{Schr}, we define the  $M$-average of $v$:
\[ \mathrm{Av}_{M}(v):=\frac{1}{|W_{M}|} \sum_{w\in W_{M}}wv \]
where $W_{M}$ denotes the absolute Weyl group of $M$.

We list some properties of averages due to \cite[Lemma 3.1]{Schr}.

\begin{lem}[{\cite[Lemma 3.1]{Schr}}]\label{lem-average-coweight}
    Let  $v\in X_{*}(A)_{\Q}$. 
\begin{enumerate}
    \item  If $\langle v, \alpha\rangle =0$ for all $\alpha \in \Delta_{M}$, we have $\mathrm{Av}_{M}(v)=v$.
    \item  If $0\le v$, we have $0\le \mathrm{Av}_{M}(v)$.
    \item If $\langle v,\alpha\rangle \le 0$ for all $\alpha\in \Delta_{M}$, we have $v \le \mathrm{Av}_{M}(v)$.
\end{enumerate}
\end{lem}

\subsubsection{\texorpdfstring{$G$}{}-bundles on Fargues-Fontaine curve}
Let $G$ be a  connected reductive group over $F$. In this subsection, we recall the basic facts about \(G\)-bundles on the Fargues–Fontaine curve following \cite{FS} and \cite{FF}. For $S=\Spa(R,R^{+})\in\AffPerf_k$, we write
$X_S$ for the \emph{relative adic Fargues--Fontaine curve}
and $X_S^{\alg}$ for the \emph{relative schematic Fargues-Fontaine curve}(cf. \cite{FS}). When $S=\mathrm{Spa}(C,C^+)$ with $C$ an algebraically closed perfectoid field, we write $X$ for $X_{S}^{\alg}$. 

Each $b\in G(\breve F)$ defines a $G$-bundle $\E_b$ on $X_{S}$ and the isomorphism class of $\E_b$ depends only on the $\sigma$-conjugacy class of $b$. We write $\Bun_{G}$ for the small $v$-stack  which sends $S\in \Perf_k $ to the groupoid of $G$-bundles over $\X_S$. Then  we get a map
$\B(G) \to | \Bun_{G} | $ which is a bijection by \cite{F}(or \cite{Ans}).  For $[b]\in B(G)$, let $\tilde{G}_b $ be the $v$-sheaf on $\Perf_k$ sending $S\in \Perf_k$ to the automorphism group $\tilde{G}_b (S)=\underline{\mathrm{Aut}}_{X_S}(\E_b)$ and  $\Bun_{G}^{[b]}$ be the sub-$v$-stack of $\Bun_G$:
\[\Bun_{G}^{[b]}\colon= \Bun_G \times_{|\Bun_G |} \{[b] \}.\]
By \cite{FS}, we have an isomorphism of small $v$-stacks:
\[\Bun_{G}^{[b]} \simeq [*/\tilde{G}_b]  .  \]In particular, if $[b]\in B(G)$ is basic, $\Bun_{G}^{[b]} \subset \Bun_{G}$ is open and $\tilde{G}_{b}=\underline{G_{b}(F)}$.
For simplicity, we set $\tilde{G}_{b}(F)\colon=\tilde{G}_{b}(C)$ for an algebraically closed perfectoid field $C$.

\subsubsection{The structure of \texorpdfstring{$\tilde{G}_{b}(F)$}{} }\label{Subsubsec-G_b(F)}
Let $C^\sharp$ be an untilt of $C$, and let $\infty\in X$ be the
corresponding closed point. Let $B_{e}=H^{0}(X\backslash\{ \infty \}, \mathcal{O}_{X})$. Set $V\colon =X\setminus\{\infty\}$. We have $V=\Spec (B_{e})$(cf. \cite{FF}). Also we write $\Bdr\colon =\Bdr(C^{\sharp})$ and $\Bpdr\colon=\Bpdr(C^{\sharp})$ for the de Rham period rings. By Beauville-Laszlo gluing, there is a bijection between the isomorphism classes of $G$-bundles on $X$ and the isomorphism classes of triples 
$(\E_e,\widehat{\E},\iota_{\E})$, where
$\E_e$ is a $G$-torsor on $V$, $\hat{\E}$ is a $G$-torsor
on $\Spec \Bpdr $, and
\[
  \iota_{\E}\colon \E_e|_{\Spec \Bdr }
  \xrightarrow{\sim} \hat{\E}|_{\Spec \Bdr }
\]
is an isomorphism. For a $G$-bundle $\E$, we write
$\E=(\E_e,\hat{\E},\iota_{\E})$ for its associated triple.

For $b\in G(\breve F)$, let $\E_{b}$ be the associated $G$-bundle on $X$. By \cite[Theorem 6.5]{Ans}, we can choose a
trivialization of $\E_{b,e}$ on $V$ and use the canonical trivialization of
$\E_b$ on $\Spec (\Bpdr) $ from \cite[Remark 1.7]{CT1}. Let $A_b\in G(\Bdr)$
represent the gluing isomorphism $\iota_b$ after choosing the trivializations. Then we can identify the automorphism group with
\[
  \tilde G_b(F)=G(\Bpdr)\cap A_b G(B_e) A_b^{-1}
  \quad\text{in }G(\Bdr).
\]
The group $\tilde G_b(F)$ also carries a decreasing filtration
$(\tilde G_b^{\ge\lambda}(F))_{\lambda\in\Q_{\ge0}}$, with
$\tilde G_b^{\ge0}(F)=\tilde G_b(F)$
(cf.~\cite[\S 1.5]{Ch}). Put
\[
  \tilde G_b^{>\lambda}(F)
  :=\bigcup_{\lambda'>\lambda}\widetilde G_b^{\ge\lambda'}(F).
\]
Let $\ad(\E_b):=\E_b\times^{G,\ad}
\operatorname{Lie}(G)$ be the adjoint bundle of $\E_{b}$, and $\ad(\E_b)_\lambda$ be the slope-$\lambda$ graded piece of its Harder-Narasimhan filtration. For every $\lambda>0$, there is a
natural isomorphism of groups
\[
  \tilde G_b^{\ge\lambda}(F)/\tilde G_b^{>\lambda}(F)
  \simeq H^0 (X,\ad(\E_b)_\lambda ).
\]

\subsection{Reduction of \texorpdfstring{$G$}{}-bundles}
We assume $G$ is quasi-split in this subsection.

\begin{defn}[{\cite[Definition 2.1]{Ch}}]
\begin{enumerate}
    \item Let $H \subseteq G$ be a closed subgroup of $G$.
    Suppose $\E$ is a $G$-bundle on $X$.
    A reduction of $\E$ to $H$ is a pair
    $(\E_{H},\iota)$, where $\E_{H}$ is an $H$-bundle
    and $\iota \colon \E_{H}\times^{H} G
    \xrightarrow{\sim} \E$ is an isomorphism of $G$-bundles. We will also write $\E_{H}$ for such a reduction if we do not need to emphasize $\iota$.

    \item Two reductions $(\E_{H},\iota)$ and
    $(\E'_{H},\iota')$ of $\mathcal{E}$ to $H$ are called
    equivalent if there exists an isomorphism
    $u \colon \E_{H} \xrightarrow{\sim} \E'_{H}$
    such that $\iota = \iota' \circ (u \times^{H} G)$.  We sometimes write a reduction $(\E_{H},\iota)$ for the equivalence class of reductions $(\E_{H},\iota)$. 
\end{enumerate}
\end{defn}

If $H=P $ is a parabolic subgroup with its Levi quotient $M$ and $(\E_{P},
\beta) $ is a reduction of a $G$-bundle $\E$, we can define its slope vector $v(\E_{P})$ by the map: 
    \[  X^{*}(P)\to \Z, \,\,  \chi \mapsto \deg \chi_{*} \E_{P}  \]
    which is Galois invariant and hence can be seen as an element of $X_{*}(A)_{\Q} $ since we have the inclusion 
    \[  \Hom_{\Z} (X^{*}(P), \Z)^{\Gamma}=X_{*} (M^{\ab})^{\Gamma} \subset X_{*}(A_{M})_\Q \subset X_{*} (A)_{Q}      \]
    where $M^{\ab}$ is the cocenter of $M$ and $A_{M} \subset A $ is a maximal split central torus of $M$.

Let $\E$ be a $G$-bundle on $X$, by \cite[$\S$5.1]{F}, there exists a canonical reduction $\E_P$ of $\E$, called the Harder-Narasimhan reduction (or HN reduction for short), to a unique standard parabolic subgroup $P$ of $G$ such that
\begin{itemize}
\item the associated $M$-bundle $\E_P\times^{P}M$ is semi-stable,  where $M$ is the Levi component of $P$,
\item  for any $\chi\in X^*(P/Z_G)\backslash\{0\}\cap \mathbb{N}\Delta_G$,  we have $\deg \chi_*\E_P>0$.
\end{itemize}
Using the Harder-Narasimhan reduction $\E_P$, we can define the slope
\[\nu_{\E}=v(\E_{P})\in X_*(A)_{\Q}\] of $\E$. By \cite{F}, we have an equality in the positive Weyl chamber
\[\nu_{\E_b}=-w_0[\nu_b],\]and 
\[ c_{1}^{G}(\E_b)=-\kappa(b) \in \pi_{1}(G)_{\Gamma}.\]

\begin{thm}[{\cite[Theorem 4.5.1]{Schi}}]
\label{thm-Schi}
Let $\E$ be a $G$-bundle on $X$.
\begin{enumerate}
\item Suppose $\E_Q$ is a reduction of $\E$ to the standard parabolic subgroup $Q$. Consider the vector
\begin{align*}
v: X^*(Q) & \longrightarrow \Z \\
\chi & \longmapsto \deg \, \chi_* \E_Q
\end{align*}
seen as an element of $X_*(A)_\Q$.  Then one has $v\leq \nu_\E$. Moreover, if this inequality is an equality,  then $Q\subset P$ and $\E_P \simeq \E_Q\times^Q P$, where $\E_P$ is the canonical reduction of $\E$.
\item The vector $\nu_\E$ can be defined as being the supremum of all such vectors $v$ associated to all possible reductions $\E_Q$ in the poset $X_* (A)_\Q$.

\end{enumerate}
\end{thm}

   The following lemma will be used frequently in the rest of the paper.
   
\begin{lem}[{\cite[Lemma 2.4]{CFS}}]\label{lem-reduction-parobolic-bundle}
   Let $\E$ and $\E'$ be two G-bundles on X with a modification     $\E|_{X\setminus\{\infty\}}\stackrel{\simeq}{\to}  \E'|_{X\setminus\{\infty\}}$.  Then for any parabolic subgroup P of G, we have a bijection
  \[    \{\text{Reductions of} \ \E \ \text{to}\ P \} \stackrel{\sim}{\to } \{\text{Reductions of}\ \E'\ \text{to}\ P \}  \]
\end{lem}

We also have some notion for reduction of $b\in G(\breve{F})$.
\begin{defn}[{\cite[Definition 2.5]{CFS}}]
Let $b\in G(\breve{F})$ be an element. For a Levi subgroup $M$  of $G$, a reduction of $b$ to $M$ is an element $b_M\in M(\breve{F})$ together with an element $g\in G(\breve{F})$, such that $b=gb_M\sigma(g)^{-1}$. Such a reduction $(b_M,g)$ is considered to be equivalent to $(h b_M \sigma(h)^{-1}, gh^{-1})$ for any $h\in M(\breve{F})$. We use the same notation and terminology for parabolic subgroups.
\end{defn}

Since $B(P)\stackrel{\sim}{\to} B(M)$, the  equivalence classes of reductions of $b$ to $M$ and the equivalence classes of the reductions of $b$ to $P$ are essentially the same.

\subsubsection{Parabolic Newton strata}
Let $P\subset G$ be a standard parabolic subgroup with a Levi decomposition $P=U\rtimes M$, where $U=R_{u}P$ and $M$ is the Levi quotient.  The maps $M\leftarrow P \rightarrow G$ induce a natural diagram \[\begin{tikzcd}
	{\Bun_{M}} & {\Bun_{P}} & {\Bun_G}
	\arrow["{\q}"', from=1-2, to=1-1]
	\arrow["{\pe}", from=1-2, to=1-3]
\end{tikzcd}\] 
Let $b_{M}\in M(\breve{F})$ and fix a section  $M\subset P$. Let $b$ and $b_P$ be the images of $b_M$ in  $G(\breve{F})$ and  $P(\breve{F})$ and let $\Bun_{P}^{[b_{M}]}\colon =\q^{-1}( \Bun_{M}^{[b_M]})$.

\begin{lem}\label{lem-parabolic-newton-strata}
\begin{enumerate}
    \item If the adjoint action of $[\nu_{b_M}]$ on $\mathrm{Lie}(U)$  has strictly negative weights, $\Bun_{P}^{[b_M]} \simeq \Bun_{G}^{[b]}$.
   
    \item  If the Newton point $[\nu_{b_M}]$ is central in $G$, $\Bun_P^{[b_M]} \simeq [*/\underline{P_{b}(F)}]$.

    \item  If $b_{M} \in M(\breve{F})$ is basic and $[\nu_{b_M}]$ is $G$-dominant, the image of $\Bun_{P}^{[b_M]}\to \Bun_{G}$ is the open substack $\Bun_{G}^{\le [b]}$.
\end{enumerate}
\end{lem}

\begin{proof}
        (1), (2) follow from \cite[Lemma 2.11]{Wu}. For (3), if the adjoint action of $[\nu_{b_M}]$ on $\mathrm{Lie}(U)$ has strictly positive weights, $\Bun_{P}^{[b_M]} \simeq \mathcal{M}_{b}$  which is the Fargues-Scholze local Chart (cf. \cite[Example V 3.4]{FS}), then it follows from \cite[Theorem V 3.7]{FS}(or \cite[Theorem 1.2]{Vi}). Otherwise, let $M'$ be the centralizer of $[\nu_{b_M}]$ in $G$. Then we have $M\subset M'$. Let $P'$ be a standard parabolic subgroup of $G$ with Levi quotient $M'$. Then it follows from the above case and (2) above.
        \end{proof}

\subsection{\texorpdfstring{$\Bpdr$}{}-affine Grassmannians and the action of \texorpdfstring{$\tilde{G}_{b}(F)$}{}}\label{subsec-Bdr}

Let $C$ be an algebraically closed perfectoid field over $\bar F$ corresponding to a closed point $ \infty $ of $X_{FF,C^{\flat}}^{\alg}$. For convenience, we set $\Bpdr := \Bpdr(C)$ and $\Bdr := \Bdr(C)$. Let $\xi$ be a generator of the kernel of $\Bpdr \to C$. 

Recall that a modification of $G$-bundle $f\colon \E_{1} \dashr \E_{2}$ (at $\infty$) is an isomorphism $f \colon \E_{1,e} \stackrel{\sim}{\to} \E_{2,e}$. Let $\E_{1}=(\E_{1,e}, \hat{\E}_{1}, \iota_{1})$ and $\E_{2}=(\E_{2,e}, \hat{\E}_{2}, \iota_{2})$, then the modification $f$ from $\E_{1}=(\E_{1,e}, \hat{\E}_{1}, \iota_{1})$ to  $\E_{2}=(\E_{2,e}, \hat{\E}_{2}, \iota_{2})$ induces an isomorphism:
\[ f_{\infty}\colon=\iota_{2}\circ f \circ \iota_{1}^{-1}\colon \hat{\E}_{1} \times_{\Spec \Bpdr}\Spec \Bdr \longrightarrow \hat{\E}_{2} \times_{\Spec \Bpdr} \Spec \Bdr. \]

 Consider the $\Bpdr$-affine Grassmannian $\Gr_{G,C}$ attached to $G$(cf. \cite[$\S$20]{SW}). Its $C$-points are given by
        \[ \Gr_{G}(C)=G(\Bdr)/G(\Bpdr). \]

For $x\in \Gr_{G}(C)$, we construct the modification $\E_{b,x}$ of $\E_{b}$
 as follows. Using the trivialization of $\hat{\E}_{b}$, we can write the triple corresponding to $\E_{b}$ as $(\E_{b,V}, \hat{\E}_{0}, \iota_{b})$ where $\hat{\E}_{0}$ is the trivial $G$-bundle on $\Spec \Bpdr $. Then $\E_{b,x}$ is given as the $G$-bundle corresponding 
to the triple $(\E_{b,V}, \hat{\E}_{0}, \iota_{x})$ where the isomorphism $\iota_x = \dot{x}^{-1}\circ \iota_{b}$ where $\dot{x} \in G(\Bdr)$ is a representative of $x\in \Gr_{G}(C)$. Moreover, the isomorphism class of the triple 
$(\E_{b,V}, \hat{\E}_{0}, \iota_{x})$ is  independent of the choice of the representative $\dot{x}$.

For $\mu \in X_{*}(T)^+$, we have the Schubert cell $\Gr_{G,\mu}$, defined as the subfunctor of $\Gr_{G,C}$, which geometric fiberwise lies in 
\[   G(\Bpdr)\mu(\xi)^{-1} G(\Bpdr)/ G(\Bpdr) \subset G(\Bdr)/G(\Bpdr), \]
where \[G(\Bdr)/G(\Bpdr)=\coprod_{\mu\in X_{*}(T)^+}G(\Bpdr) \mu(\xi)^{-1}G(\Bpdr)/G(\Bpdr)\]by Cartan decomposition. We call a modification $f\colon \E_{b} \dashrightarrow \E_{b,x}$ of type $\mu$ if the associated point  $x\in \Gr_{G,\mu}(C)$.

For $[b']\in B(G)$, we set
\[\Gr_{G,\mu,b}^{[b']}(C)\colon = \{x\in \Gr_{G,\mu}(C)| \E_{b,x} \simeq \E_{b'}    \}
\]
When it is non-empty, it is called the \emph{Newton stratum} of $\Gr_{G,\mu}$  associated with $[b']$. If $[b']$ is basic, we call them the \emph{admissible loci},
or \emph{$p$-adic period domains}, and denote it by
$\Gr_{G,\mu,b}^{a}$.

As $\hat{\E}_{b}$ is canonically trivialized, we have an inclusion $\alpha_{b,G}\colon \tilde{G}_{b}(F) \to G(\Bpdr)$. The action of $\tilde{G}_{b}(F)$ on $\Gr_{G}(C)$ is given by left multiplication via $\alpha_{b,G}$.

\begin{lem}[{\cite[Lemma 1.13]{Ch}}]
    Let $\gamma \in \tilde{G}_{b}(F)$. For any $x\in \Gr_{G}(C)$, the automorphism $\gamma\colon \E_{b} \stackrel{\sim}{\to} \E_{b}$ induces an automorphism 
    \[ \tilde{\gamma}\colon \E_{b,x} \stackrel{\sim}{\to}  \E_{b,\gamma(x)}\] such that the following diagram is commutative:
   \[\xymatrix{\E_{b|X\backslash\{\infty\}}\ar[r]^{\gamma}\ar[d]_{\mathrm{Id}}&\E_{b|X\backslash\{\infty\}}\ar[d]^{\mathrm{Id}}\\ \E_{b,x|X\backslash\{\infty\}}\ar[r]^{\tilde{\gamma}}&\E_{b, \gamma(x)| X\backslash\{\infty\}}}\]
    
\end{lem}

\begin{proof}
    It follows from $\tilde{G}_{b}(F)=G(\Bpdr)\cap A_{b} G(B_e )A_{b}^{-1}$.
\end{proof}

Then the $\tilde{G}_{b}(F)$-action preserves the Newton stratum $\Gr_{G,\mu,b}^{[b']}(C)$ and hence the admissible locus.

\begin{rmk}\label{rmk-property-newton-strata}
    \begin{enumerate}
        \item If $\Gr_{G_{\ad},\mu_{\ad},b_{\ad}}^{a} \ne \emptyset$, $G\to G_{\ad}$ induces a bijection:
        \[\Gr_{G,\mu,b}^{a}(C,C^+ )=\Gr_{G_{\ad},\mu_{\ad},b_{\ad}}^{a}(C,C^{+}).\] 
        
        \item  $\Gr_{G,\mu,b}^{a}$ is non-empty if and only if $[b]\in A_{Z}(G,\mu)$.
        \item  Let $[b]\in B(G)$. If the Newton stratum $\Gr_{G,\mu,b}^{[b']}$ is non-empty, $[b']\in B(G,\varepsilon, \delta)$ with $\varepsilon =\kappa_{G}([b])-\mu^{\sharp}$ and $\delta=[\nu_{b}]-w_{0}\mu^{\diamond}$ by \cite[Proposition 3.11]{Wu}. In particular, when $[b]$ is basic, $\Gr_{G,\mu,b}^{[b']} \ne \emptyset$ if and only if $[b'] \in B(G,\varepsilon, \delta)$ by (\cite[A.10]{Ra}, \cite[Proposition 5.2]{CFS}, \cite[Corollary 5.20]{Vi}). 
    \end{enumerate}
\end{rmk}

\subsection{\texorpdfstring{$\Bpdr$}{}-Grassmannians for parabolic subgroups}\label{gen-semi-infinite}
Let $P\subset G$ be a parabolic subgroup over $F$ with Levi factor $M$. In this subsection, we review $\Bpdr$-affine Grassmannian $\Gr_{P}$ for parabolic subgroup $P$ following \cite[$\S$VI]{FS}. Assume that $G$ is quasi-split with a fixed maximal torus $T$ and a Borel subgroup $B$ such that $T\subset B\subset P$. Let $M$ be a standard Levi-subgroup of $G$  and $U=R_{u}P$ be the unipotent radical.  We denote the corresponding sets of $G$ and $M$-dominant cocharacters by \(X_*(T)^+\) and $X_*(T)^+_M$, respectively, and their Bruhat orders by $\le$ and $\le_M $.  We have a natural diagram: \[ \Gr_{M} \stackrel{\pr}{\longleftarrow} \Gr_{P}\stackrel{q}{\longrightarrow} \Gr_{G} \]

Let $\lambda\in X_*(T)_{M}^{+}$ be an $M$-dominant cocharacter. We define
\[
\mathrm{S}_{P,\lambda}:=\pr^{-1} (\Gr_{M,\lambda})
\]
 So $S_{P,\lambda} \subset \Gr_{G,C}$ by \cite[Proposition VI 3.1]{FS} is locally closed.

Let $\mu \in X_* (T)^+$ be a $G$-dominant cocharacter. Set \[S_{M}(\mu):=\{\lambda \in X_* (T)_{M}^+ | \Gr_{G,\mu} \cap S_{P,\lambda} \ne \emptyset \}\]And we have a decomposition of $\Gr_{G,\mu}$(on geometric points):
\[       \Gr_{G,\mu}=\coprod_{\lambda \in S_{M}(\mu)}   S_{P,\lambda} \cap \Gr_{G,\mu}  \]
Denote $\Gr_{P,\lambda}^{\mu}\colon = S_{P,\lambda}\cap \Gr_{G,\mu}$ and we call this  the generalised Mirković-Vilonen Intersections. And there is a correspondence:
\[\begin{tikzcd}
	& {\Gr_{P,\lambda}^{\mu}} \\
	{\Gr_{M,\lambda}} && {\Gr_{G,\mu}}
	\arrow["{\pr_{\lambda}}"', from=1-2, to=2-1]
	\arrow["{q_{\mu}}", from=1-2, to=2-3]
\end{tikzcd}\]
For the set $S_{M}(\mu)$, by \cite[Lemma 1.8]{CT}, we only need to check it is non-empty at one geometric point. For the description of $S_{M}(\mu)$, we have the following result.

\begin{lem}\label{lem-set-S_M}
    \begin{enumerate}
        \item  There are inclusions of finite sets:
        \[ \Sigma(\mu)_{M-max}\subset S_{M}(\mu) \subset \Sigma (\mu)_{M-dom}  \]
        where $\Sigma(\mu)_{M-dom}$ denotes the set of $M$-dominant cocharacters $\lambda \in X_{*}(T)$ such that $(\lambda)_{dom} \le \mu$, and $\Sigma(\mu)_{M-max}$ in $\Sigma(\mu)_{M-dom}$ denotes the set of elements  that are maximal with respect to the partial order $\le_{M}$. In particular, when $\mu$ is minuscule or $M = T$ is the maximal torus, the inclusions become equalities.
    \item   For $\lambda \in S_{M}(\mu)$, if $\lambda =\mu $ on $\pi_{1}(M)$, we have $\lambda=\mu$. Similarly, if $\lambda=w_{0}\mu$ on $\pi_{1}(M)$, we have $\lambda=\tilde{w}_{0}\mu$, here $\tilde{w}_{0}\mu$ is $M$-dominant representative of $w_{0}\mu$.
    \end{enumerate}
\end{lem}

\begin{proof}
      For (1), it follows from \cite[Lemma 1.9(1)]{CT}. For (2), it follows from \cite[Lemma 2.2]{Kot3}(cf. \cite[Lemma 3.14(3)]{Wu}).
\end{proof}

Also for $\lambda \in X_{*}(T)_{M}^{+}$, we have the Schubert cell $\Gr_{P,\lambda}$, defined as the subfunctor of $\Gr_{P,C}$, which geometric fiberwise lies in 
\[   P(\Bpdr)\lambda(\xi)^{-1} P(\Bpdr)/ P(\Bpdr) \subset P(\Bdr)/P(\Bpdr). \]Now we  state some results of the generalised Mirković-Vilonen Intersections $\Gr_{P,\lambda}^{\mu}$.
\begin{lem}\label{lem-generalized-mv-intersection}Let $\lambda \in S_{M}(\mu)$. Then we have the following result.
    \begin{enumerate}
        \item When $\lambda =w\mu  \in X_{*}(T)_{M}^+$ for some $w\in W$, we have
        \[ \Gr_{P,\lambda}^{\mu}=\Gr_{P,w\mu}.    \]
        \item  When $\lambda=\tilde{w}_{0}\mu $ on $\pi_{1}(M)_{\Gamma}$, the map $\Gr_{P,\lambda} \to \Gr_{G,\mu}$ is a topologically dense open immersion.
    \end{enumerate}
\end{lem}
\begin{proof}
     It follows from \cite[ Proposition 3.5]{Wu}.
\end{proof}

\subsubsection{Relation with Newton stratification}

 Fix a section $M\subset P$, let $b\in G(\breve{F})$ and $(b_{M}, g)$ be a reduction of $b$ to $M$, $b_{P} \in P(\breve{F})$ is the image of $b_{M}$. Let $\E^{G}_{b_M}$ be the $G$-bundle associated to $b_{M}\in M(\breve{F})\subset G(\breve{F})$. Then the element $g$ induces an isomorphism $\E_{b_{M}}^{G} \simeq \E_{b}$. Let $x\colon \Spa (C,C^{+}) \to \Gr_{G}$ be a
geometric point and let $y$ be the preimage of $x$ via the bijection $\Gr_{P}(C,C^+ ) \stackrel{\sim}{\to}\Gr_{G}(C,C^+ )$ given by the Iwasawa decomposition. The element $g$ also induces an isomorphism $ \E^{G}_{b_{M},x} \stackrel{\sim}{\to}\E_{b,gx}$(cf. \cite[Remark 1.13]{CT1}). By Lemma \ref{lem-reduction-parobolic-bundle}, the $P$-reduction $(\E_{b_P},g)$ of $\E_{b}$ induces a $P$-reduction $(\E_{b_P ,y},g)$  of $\E_{b,gx}$ via the modification $f_{gx}\colon \E_{b} \dashrightarrow \E_{b,gx}$.  Then we have the following Lemma.

\begin{lem}[{\cite[Lemma 2.6]{CFS},\cite[Lemma 3.10]{Vi}, \cite[Lemma 6.6]{Sh},\cite[Proposition 1.12]{CT}}]\label{lem-P-reduction-induby-modification-geopoint}
Keep the notations above. We have a natural isomorphism:   \[  \E_{b_P , y} \times^{P} M \simeq \E_{b_{M}, \pr (y)} \]where $\pr\colon \Gr_{P}(C,C^{+})\to \Gr_{M}(C,C^{+})$ is the projection. In particular, if $y\in \Gr_{P,\lambda}^{\mu}(C,C^{+})$, let $\E_{M}=\E_{b_{P},y}\times^{P} M$, we have 
\[ \kappa_{M}(b_{M})-\lambda^{\sharp_M}=-c_{1}^{M}(\E_{M}) . \]

\end{lem}

\begin{defn}\label{def-extension-Gbundle-fromlevi}
    Let $M$ be a standard Levi subgroup of $G$, with $P$ the corresponding standard parabolic subgroup. Let $[b'] \in B(G) $ and $[b'_M]\in B(M)$. We say that $[b']$ is an extension of $[b_{M}']$ if $\E_{b'}$ has a reduction $(\E_{b'})_{P}$ to $P$ such that $(\E_{b'})_{P}\times^{P} M \simeq \E_{b'_M}$ .   
\end{defn}

Let $b\in G(\breve{F})$ be non-basic and $U=R_{u}(P)$. Let $(b_{M}, g)$ be a reduction of $b$ to $M$ such that the adjoint action of $[\nu_{b_M}]$ on $\mathrm{Lie}(U)$ has strictly negative weights. In particular, such a reduction is unique by Lemma \ref{lem-parabolic-newton-strata}. Then, for every $\lambda \in S_{M}(\mu)$  and for every $[b']\in B(G)$, we have
\begin{equation}\label{eqn_comparison Newton stratification}
\pr_{\lambda}(\Gr_{P,\lambda}^{\mu}(C) \cap g^{-1}\Gr_{G, \mu, b}^{[b']}(C)) \subset \coprod_{ [b']\text{ is an  extension of }[b_M'] }\Gr_{M, \lambda, b_M}^{[b'_M]}(C).
\end{equation}

\begin{prop}[{\cite[Proposition 4.6]{CT1}}]\label{prop:modification M to G} 
The inclusion in (\ref{eqn_comparison Newton stratification}) is an equality.
\end{prop}

\begin{proof}
We adopt the proof of \cite[Proposition 4.6]{CT1} here. First, we may assume $g=1$ by the proof of \cite[Proposition 4.6]{CT1}. Let $[b'_M]\in B(M)$ such that $[b']$ is an  extension of $[b_M']$ and $\Gr_{M,\lambda,b_{M}}^{[b'_M]} \ne \emptyset$. Let $x'\in \Gr_{M,\lambda,b_M }^{[b_M']}(C)$. We need to find $x\in \Gr_{P,\lambda}^{\mu} (C)\cap \mathcal \Gr_{G,\mu,b}^{[b']}(C)$ such that $\pr_{\lambda}(x)=x'$. Write $V=X\setminus\{\infty\}$. Recall that $\E_{b_M'}=\E_{b_M,x'}$ is a modification of $\mathcal E_{b_M}$, so there is an isomorphism 
\begin{equation}\label{eq:iso-M-bundles-over-V}
 \E_{b_M}|_{V}\stackrel{\sim}{\longrightarrow} \E_{b_M,x'}|_{V}=\E_{b'_M}|_{V}\simeq\mathcal E_{b',P}|_{V}\times^P M\end{equation} of $M$-bundles over $V$, where $\mathcal E_{b',P}$ is a $P$-reduction of $\E_{b'}$ as $[b']$ is an extension of $[b'_M]$. Let $b_{P}\in P(\breve{F})$ be the image of $b_{M}$ via the inclusion $M\to P$. From Chen-Tong's argument, we can extend this isomorphism to a modification of $P$-bundles over $V$ \begin{equation}\label{eq:iso-P-bundles-over-V}\mathcal E_{b_P}|_V \stackrel{\sim}{\longrightarrow} \mathcal E_{b',P}|_V.\end{equation}

On the other hand, this modification (\ref{eq:iso-P-bundles-over-V}) corresponds to a coset\[Ax_P P(B_{dR}^+)\in \Gr_{P}(C)=P(\Bdr)/P(\Bpdr),\]whose image in $\Gr_{M}(C)=M(\Bdr)/M(\Bpdr)$ is $x' \in \Gr_{M,\lambda}(C)$ and here $A:=A_{b_M}\in M(\Bdr)$ is the Beauville–Laszlo gluing data for  $\E_{b_M}$ as in $\S$\ref{Subsubsec-G_b(F)}. As $\lambda \in S_{M}(\mu)$, we can take $\tilde{u}\in U (\Bdr)$  such that $\tilde{u}A x_{P} P(\Bpdr) \in \Gr_{G,\mu}(C)$ from the bijection \[P(\Bdr)/P(\Bpdr) \stackrel{\sim}{\to } G(\Bdr)/G(\Bpdr). \]
From Lemma \ref{lem-unipotent}, we can write $\tilde{u}$ as \[ \tilde{u}=\tilde{u}' A\tilde{u}'' A^{-1}\] with $\tilde{u}'\in U(\Bpdr)$ and $\tilde{u}''\in U(B_e)$. Now, composing \eqref{eq:iso-P-bundles-over-V} with $ \tilde{u}'' \in G(B_e )$, we get a new modification $\E_{b_P}|_V \stackrel{\sim}{\longrightarrow} \E_{b',P}|_V$ compatible with (\ref{eq:iso-M-bundles-over-V}). As $A\tilde{u}'' x_{P} P(\Bpdr)  \in G(\Bpdr) \mu^{-1}(\xi) G(\Bpdr)/ G(\Bpdr)=\Gr_{G,\mu}(C)$, we deduce a modification of type $\mu$: \[ \E_{b}|_V\stackrel{\sim}{\longrightarrow} \E_{b'}|_{V}, \]or equivalently, a point $x\in \mathcal \Gr_{G,\mu,b}^{[b']}(C)$ lying above $x'$. This completes the proof of our proposition.

\end{proof}
\begin{lem}\label{lem-unipotent}
     Keep the notations in the proof above. Then the map
   \[
\begin{aligned}
          U(\Bpdr) \times  U(B_e)  &\longrightarrow U(\Bdr) \\
                (n', n'') &\longmapsto n' An''A^{-1}
\end{aligned}
\]    
is surjective. 
\end{lem}

\begin{proof}
  Let $\mathcal{U}=\E_{b_{M}}\times^{M} U$ where $M$ acts on $U$ by conjugation. As $U$ admits the filtration by commutator subgroups (cf. \cite[Lemma 3.7]{HI}), $\mathcal{U}$ admits a filtration whose successive quotients are semistable vector bundles with nonnegative slopes. Then $H^{1}(X,\mathcal{U})=0$.
 Then the result follows from \[ H^{1}(X,\mathcal{U})=U(\Bpdr) \backslash U(\Bdr )    / (A U(B_{e})A^{-1}) \]by Beauville–Laszlo gluing.
\end{proof}

\begin{rmk}
    For $G=\mathrm{GL}_n$, Hong uses this argument to characterize the
existence of a minuscule effective modification in terms of extensions
of vector bundles(cf. \cite[Proposition~3.1.9]{Hong}). Actually, the equality in \eqref{eqn_comparison Newton stratification} holds for any reduction $(b_M,g)$ of $b$ to $M$ for which $H^1(X,\E_{b_M}\times^M U)=1$. 
\end{rmk}

\subsection{Weakly admissible locus}\label{section-wa}
Let $\mu \in X_{*}(T)^{+}$. In the minuscule case, Rapoport and Zink defined the weakly admissible locus
\[\mathcal{F}(G, \mu, b)^{wa}\subseteq \mathcal{F}(G, \mu)\] associated to $(G,b,\mu)$, based on Fontaine's condition of weak admissibility for filtered isocrystals. For non-minuscule $\mu$, Shen(\cite{Sh}) and Nguyen and Viehmann(\cite{NV})
define Harder-Narasimhan stratification on $\Gr_{G,\mu}$ for $(G,1,\mu)$(or more generally basic $b$) based on a result of \cite{CI}. Later, following the approach of Cornut \cite{Cor1}, Chen and Tong \cite{CT} prove that the Harder-Narasimhan filtration
for isocrystals equipped with a $\Bpdr$-lattice is compatible
with tensor products for arbitrary Newton slopes. Using this, they can define Harder-Narasimhan stratification on $\Bpdr$-affine Grassmannian $\Gr_{G, \mu}$ in \cite[$\S$3]{CT} for an arbitrary triple $(G,b,\mu)$. Then we define the weakly admissible locus 
\[ \Gr_{G,\mu,b}^{wa} \subseteq \Gr_{G,\mu} \]associated to any $(G,b,\mu)$. When $\mu$ is minuscule, this definition is compatible with the previous one. Specifically, via the Bialynicki-Birula map (denoted $\text{BB}$), we have 
$\text{BB}(\Gr_{G,\mu,b}^{wa})=\mathcal{F}(G, \mu, b)^{wa,\diamond}$.
But for non-minuscule $\mu$, $ \Gr_{G,\mu,b}^{wa} \supset  BB^{-1}(\mathcal{F}(G, \mu, b)^{wa,\diamond})$ in general(cf. \cite[$\S$2.4]{Sh},\cite[Remark 5.2]{NV},\cite[Proposition 5.6]{CT}).
Now we recall its definition.

Let $C/\breve{F}$ be a complete algebraically closed field. For $x\in \Gr_{G,\mu}(C)$, Chen and Tong define a map:
\[ \text{HN}_{b}: \Gr_{G,\mu}(C) \to \N(G), \, x\mapsto \text{HN}_{b}(x) . \]
Here $\text{HN}_{b}(x) \in \N(G)$ satisfies the following property:
$-w_{0}\text{HN}_{b}(x)$ is a slope vector
$v_{(b_{Q},Q)}=v((\E_{b,x})_{Q})$ where $b_{Q}$ is a reduction of $b$ to a standard parabolic subgroup $Q$ and $(\E_{b,x})_{Q}$ is a reduction of $\E_{b,x} $ induced by the reduction $\E_{b_{Q}}$ of $\E_{b}$ by Lemma \ref{lem-reduction-parobolic-bundle} satisfying certain conditions(cf. \cite[Corollary 3.7]{CT}).

 Let
\[\Gr_{G, \mu, b}^{wa}(C):=\{x\in \Gr_{G,\mu}(C)| \text{HN}_{b}(x) \,\text{is central}\}.\]
This defines the weakly admissible locus $\Gr_{G,\mu,b}^{wa}$ which is open in $\Gr_{G,\mu}$ by \cite[Proposition 3.10]{CT}.
Also we can get an $\text{HN}$-vector on $B(G)$ where $\text{HN}(b,x)$ is the unique $b'\in B(G)$ such that $[\nu_{b'}]=\text{HN}_{b}(x)$ and $\kappa(b')=\kappa(b)-\mu^{\sharp}$. Then the weakly admissible locus can be also defined like this:
 \[\Gr_{G, \mu, b}^{wa}(C):=\{x\in \Gr_{G,\mu}(C)| \text{HN}(b,x) \,\text{is basic}\}.\]

\begin{rmk}\label{rmk-properties-wa}
\begin{enumerate}\item Let $b, b'\in G(\breve F)$ with  $[b]=[b']\in B(G)$,  then $\Gr_{G, \mu, b}^{wa} \simeq \Gr_{G, \mu, b'}^{wa}$.
\item By \cite[Lemma 5.4]{CT}, $\Gr_{G,\mu,b}^{wa}$ is non-empty if and only if $[b]\in A_{Z}(G,\mu)$.
\item By \cite[Proposition 4.1]{CT}, we have 
\[ \Gr_{G,\mu,b}^{wa} = \Gr_{G_{\ad},\mu_{\ad},b_{\ad}}^{wa} \]
Then we only need to deal with case when $[b]\in A(G,\mu)$ in the proof of our main result.
\item Let $H=G_{b_0}$ be an inner twist of $G$ with $b_{0}\in G(\breve{F})$ basic. The inner twisting  induces a bijection $B(G)\stackrel{\sim}{\to} B(H): [b]\to [b^{H}]$. Also the inner twisting induces an isomorphism $\Gr_{G,\breve{F}} \stackrel{\sim}{\mapsto} \Gr_{H,\breve{F}}$ on which the Harder-Narasimhan stratifications on both sides are compatible by \cite[Proposition 3.3]{CT} i.e 
\[\Gr_{G,\mu,b}^{wa} =  \Gr_{H,\mu,b^{H}}^{wa}.\]
\end{enumerate}
\end{rmk}

The following proposition can be deduced from the definition of $\text{HN}_{b}(x)$.

\begin{prop}\label{prop_wa}
Assume that $G$ is quasi-split. Let $[b]\in A(G, \mu)$ and $x\in \Gr_{G,\mu}(C)$. Then the pair $(b, x)$ is weakly admissible if and only if for any standard parabolic $P$ with Levi component $M$, any reduction $b_M$ of $b$ to $M$, and any $\chi\in X^\ast(P/Z_G)^+$ where $Z_G$ is the center of $G$, we have \[\deg\chi_\ast (\E_{b,x})_P\leq 0,\] where $(\E_{b, x})_P$ is the reduction to $P$ of $\E_{b, x}$ induced by the reduction $\E_{b_M}\times^{M}P$ of $\E_b$ by Lemma \ref{lem-reduction-parobolic-bundle}.
\end{prop}

\section{Hodge-Newton decomposability}\label{section_HN-decomposable}
Let $\mu \in X_{*}(T)^{+}$ and $M_{b}$ be the centralizer of $[\nu_b]$. 

First we recall the definition of Hodge-Newton decomposability condition following \cite[$\S$3]{Ch}.

\begin{defn}
\begin{enumerate}
    \item  A triple $(G,b,\delta)$ with $\delta\in X_*(A)^+_{\Q}$ is called Hodge-Newton-decomposable (or HN-decomposable for short) if $[b]\in B(G, \e, \delta)$ with $\e=\kappa_G(b)\in \pi_1(G)_{\Gamma}$ and there exists a strict standard Levi subgroup $M$ of the quasi-split inner form $H$ of $G$ containing $M_b$, such that $\delta-[\nu_b]\in\langle\Phi^\vee_{0,M}\rangle_{\Q}$. Otherwise, the triple $(G,b,\delta)$ is called Hodge-Newton-indecomposable (or HN-indecomposable for short).
    \item  We say the triple $(G,b,\mu)$ is HN-decomposable if $[b]\in A(G,\mu)$ and there exists a strict standard Levi subgroup $M$ of the quasi-split inner form $H$ of $G$ containing $M_b$, such that $\mu^{\diamond}-[\nu_b]\in\langle\Phi^\vee_{0,M}\rangle_{\Q}$. Otherwise, the triple $(G,b,\mu)$ is HN-indecomposable.
\item The generalized Kottwitz set $B(G, \e, \delta)$ is called fully Hodge-Newton decomposable, if for any non-basic $[b]\in B(G,\e, \delta)$, the triple $(G, b,\delta)$ is HN-decomposable. In particular, a pair $(G, \mu)$ is called  fully HN-decomposable if the Kottwitz set $B(G,\mu)=B(G,\mu^{\sharp},\mu^{\diamond})$ is fully Hodge-Newton decomposable.
\end{enumerate}
\end{defn}

Assume that $G$ is quasi-split in the following. Then $b$ admits a canonical  reduction $b_{M_b}$ to $M_b$
such that $\nu_{b_{M_b}}=[\nu_b]$ (cf. \cite[Proposition~6.2]{Kot1}). In the proof of our main results, we need two lemmas following \cite[$\S$3]{Ch}. Let $\alpha \in \Delta_{G,0}$, we write $\alpha^{\vee}\in \Delta_{G,0}^{\vee}$ for the corresponding relative coroot.  For a standard Levi-subgroup $M$, we denote $\tilde{w}_{0}\mu$ for the $M$-dominant representative of $w_{0}\mu$ and $\mu_{M}^{-1}$ for the $M$-dominant representative of $-\mu$. In particular, we write $\mu^{-1}$ for the $G$-dominant representative of $-\mu$.

\begin{lem}[{\cite[Corollary 3.4]{Ch}}]\label{lem_HN-indecomp}Suppose that $G$ is quasi-split. Let $[b]\in A(G, \mu)$. Then the following two conditions are equivalent:
\begin{enumerate}
\item the triple $(G, b,\mu)$ is HN-indecomposable,
\item for all $\alpha\in\Delta_0$, $\langle [\nu_b],\alpha\rangle >0$ implies the coefficient of $\alpha^\vee$ in $\mu^{\diamond}-[\nu_b]$ is positive.
\end{enumerate}
\end{lem}

\begin{lem}[{\cite[Corollary 3.5]{Ch}}]\label{lem-HN-decomp}Suppose that $G$ is quasi-split. Suppose $[b]\in B(G, \mu^{\sharp}+\e, \mu^{\diamond})$ for some $\e\in \pi_1(G)_{\Gamma, tor}$ and $(G,b,\mu)$ is HN-decomposable. Then there exists a unique strict standard Levi subgroup $M$ containing $w_{0}M_{b}w_{0}^{-1}$, a unique element $\e_M\in \pi_1(M)_{\Gamma, tor}$ and a reduction $\tilde{b}_M$ such that \begin{enumerate}
\item $\e$ is the image of $w_0\e_M$ under the natural map $\pi_1(M)_{\Gamma}\rightarrow \pi_1(G)_{\Gamma}$,

\item $[\tilde{b}_M]\in B(M, (w_{0}\mu)^{\sharp_M}+\e_M,(\tilde{w}_{0}\mu)^{\diamond})$,

\item $(M,  \tilde{b}_M, \tilde{w}_{0}\mu )$ is HN-indecomposable.
\end{enumerate}
\end{lem}

\begin{proof}
   Let $M_1$ be the standard Levi subgroup of $G$ such that:
\[
\Delta_{M_1,0}
= \Delta_{M_b,0} \cup \{\alpha \in \Delta_0 \mid n_\alpha > 0\},
\]
where $\mu^\diamond - [\nu_b]
= \sum_{\alpha \in \Delta_0} n_\alpha \alpha^\vee$
with $n_\alpha \geq 0$.
Let $b_{M_1}$ be the reduction of $b$ to $M_1$ deduced from its
canonical reduction to $M_b$ combined with the inclusion
$M_b \subseteq M_1$.
Then it's easy to see $(M_1,b_{M_1},\mu)$ is HN-indecomposable
and $M_1$ is the unique standard Levi subgroup with this property.
Let $M = w_0 M_1 w_0^{-1}$, $\tilde{b}_{M}=w_{0} b_{M_1} \sigma(w_0 )^{-1}$ and $\e_{M}=\kappa_{M}([\tilde{b}_{M}])-(w_{0}\mu)^{\sharp_M}$. Then $[\tilde{b}_M] \in A(M,\tilde{w}_{0}\mu)$, and we have $\e_{M} \in \pi_{1}(M)_{\Gamma,tor}$ and $w_{0}\e_{M}$ maps to $\e$. The uniqueness of $\e_M$ follows from \cite[Lemma 1.8(1)]{Ch}. The other two conditions can be checked directly.
\end{proof}

\begin{rmk}\label{rmk-bounded-HN-decomp}
    In Lemma \ref{lem-HN-decomp}, if $\mu_{1}\le \mu \in X_{*}(T)^+$ and $[\nu_b] \le \mu_{1}^{\diamond}$, then the triple $(G,b, \mu_{1})$ is also HN-decomposable. And the reduction $\tilde{b}_M $ in Lemma \ref{lem-HN-decomp} also satisfies
    $ [\tilde{b}_{M}] \in B(M, (\tilde{w}_{0}\mu_{1})^{\sharp_M}+\e_M,(\tilde{w}_{0}\mu_{1})^{\diamond})$, but $(M,\tilde{b}_{M},\tilde{w}_{0}\mu_{1})$ is not HN-indecomposable necessarily.
\end{rmk}

For the rest of this section, we assume $G$ is quasi-split and $[b]\in A(G, \mu)$ such that $(G,b,\mu)$ is HN-decomposable. From Lemma \ref{lem-HN-decomp}, we can find a unique strict standard Levi subgroup $M$, a unique element $\e_M\in \pi_1(M)_{\Gamma, tor}$ and a reduction $\tilde{b}_M$ satisfying the conditions in Lemma \ref{lem-HN-decomp}. Let $P$ be the standard parabolic subgroup associated with $M$, consider the decomposition of $\Gr_{G,\mu}$ (on geometric points) with respect to $P$:
\[   \Gr_{G,\mu} = \coprod_{\lambda \in S_{M}(\mu)} 
\Gr_{P,\lambda}^{\mu}   \]
Let $\tilde{b}_P$ be the image of $\tilde{b}_{M}$ in $P(\breve{F})$. Then the $P$-bundle $\E_{\tilde{b}_P}$ is a unique $P$-reduction of $\E_{b}$ and $\Aut(\E_{\tilde{b}_P})=\tilde{G}_{b}$ by Lemma \ref{lem-parabolic-newton-strata}.

Before proving the main result of this subsection, we prove one lemma first:

\begin{lem}\label{lem-wa-semi-infinite-orbit}
    $\Gr_{G,\mu,b}^{wa} \subset \Gr_{P, \tilde{w}_{0}\mu}$.
\end{lem}

\begin{proof}
    Suppose $\Gr_{G, \mu, b}^{wa}(C)\cap \Gr_{P,\lambda}^{\mu}(C)\neq \emptyset$ for some $\lambda \in S_{M}(\mu)$. We want to show $\lambda=\tilde{w}_{0}\mu$.  For any $x\in \Gr_{G, \mu, b}^{wa}(C) \cap \Gr_{P,\lambda}^{\mu}(C)$, from Lemma  \ref{lem-P-reduction-induby-modification-geopoint}, we have \[(\E_{b, x})_P \times^{P} M \simeq\E_{\tilde b_M, \mathrm{pr}_{\lambda}(x)}.\] 
    Since $[\tilde{b}_M]\in A(M, \tilde{w}_0\mu)$, we have \[c_1^M(\E_{\tilde{b}_M, \mathrm{pr}_{\lambda}(x)})=(\lambda)^\sharp-\kappa_M(\tilde{b}_M)=(\lambda)^{\sharp}-(w_0\mu)^{\sharp} \text{ in }\pi_1(M)_{\Gamma}\otimes\Q.\]
    The weak semi-stability  of $\E_{b,x}$ implies that  \[(\lambda)^{\sharp}-(w_0\mu)^{\sharp} \le 0 \text{ in }\pi_1(M)_{\Gamma}\otimes\Q,\]
    Also $w_{0}\mu \le \lambda$ which means $(\lambda)^{\sharp}=(w_0\mu)^{\sharp}$ in $\pi_1(M)_{\Gamma}\otimes \Q$ and hence $(\lambda)^{\sharp}=(w_0\mu)^{\sharp}$ in $\pi_1(M)_{\Gamma}$ by \cite[Lemma 1.8]{Ch}. Since $M$ is defined over $F$ and $w_{0}\mu \le \lambda$, we can deduce that $w_{0}\mu=\lambda $ in $\pi_{1}(M)$. Then $\lambda=\tilde{w}_{0}\mu$ by Lemma \ref{lem-set-S_M} and hence $\Gr_{G, \mu, b}^{wa} \subset \Gr_{P,\tilde{w}_{0}\mu}^{\mu}=\Gr_{P,\tilde{w}_{0}\mu}$.
\end{proof}

Then we have an inclusion:
\[ \Gr_{G,\mu,b}^{a}\subset \Gr_{G,\mu,b}^{wa} \subset \Gr_{P,\tilde{w}_{0}\mu}.  \]
Consider the projection $\pr_{\tilde{w}_{0}\mu}\colon \Gr_{P,\tilde{w}_{0}\mu}\to \Gr_{M,\tilde{w}_{0}\mu}$, and we define \[ \Gr_{P,\tilde{w}_{0}\mu,\tilde{b}_{P}}^{a}\colon =\pr_{\tilde{w}_{0}\mu}^{-1}(\Gr_{M,\tilde{w}_{0}\mu,\tilde{b}_{M}}^{a}) \]and
\[\Gr_{P,\tilde{w}_{0}\mu,\tilde{b}_{P}}^{wa}\colon =\pr_{\tilde{w}_{0}\mu}^{-1}(\Gr_{M,\tilde{w}_{0}\mu,\tilde{b}_{M}}^{wa}) \]

We also need the following fact which appeared in the proof of \cite[Lemma 6.4]{CFS}.
\begin{lem}\label{lemma_reduction two parabolic}
Let $\E$ be a $G$-bundle and let $P'\subseteq P$ be a standard parabolic subgroup of $G$ contained in $P$. There is a bijection between
\begin{itemize}
\item reductions $\E_{P'}$ of $\E$ to $P'$,
\item reductions $\E_P$ to $P$ together with a reduction $(\E_P\times^P M)_{M\cap P'}$ of $\E_P\times^P M$ to $M\cap P'$.
\end{itemize}
    Moreover, this bijection identifies $\E_{P'}\times^{P'}M'$ and $(\E_P\times^P M)_{M\cap P'}\times^{M\cap P'}M'$, where $M'$ is the Levi component of $P'$.
\end{lem}

The following proposition is a generalization of \cite[Proposition 3.7]{Ch} which is a key ingredient to the proof of the main result.

\begin{prop}\label{Prop_preimage_a and wa} Suppose $G$ is quasi-split. Let $[b]\in A(G, \mu)$ such that $(G, b,\mu)$ is HN-decomposable. Let $M\subseteq G$ be the strict standard Levi subgroup such that $(M, \tilde{b}_M,\tilde{w}_0\mu)$ is HN-indecomposable as in Lemma \ref{lem-HN-decomp}. Then \[\Gr_{P,\tilde{w}_{0}\mu,\tilde{b}_{P}}^{a}=\Gr_{G, \mu, b}^{a} ,\]
\[\Gr_{P,\tilde{w}_{0}\mu,\tilde{b}_{P}}^{wa}=\Gr_{G, \mu, b}^{wa}.\]
\end{prop}

\begin{proof}
Let $[b']\in B(G)$ be basic and  $\kappa([b'])=\kappa([b])-\mu^{\sharp}$. For the first assertion, as $i_{\mu}\colon \Gr_{P,\tilde{w}_{0}\mu} \to \Gr_{G,\mu} $ is an open immersion by Lemma \ref{lem-generalized-mv-intersection}, it suffices to show \[ \Gr_{P,\tilde{w}_{0}\mu,\tilde{b}_{P}}^{a}(C) \rightarrow \Gr_{G, \mu, b}^{a} (C)\] is surjective for any complete algebraically closed field $C$ over $\breve{E}$. For any $x\in \Gr_{G, \mu, b}^{a}(C)$, by Lemma \ref{lem-wa-semi-infinite-orbit}, there exists $y \in \Gr_{P,\tilde{w}_{0}\mu}(C)$ such that   $i_{\mu}(y)=x \in \Gr_{G,\mu}(C)$ and $\E_{\tilde{b}_P, y}$ is a $P$-reduction of $\E_{b'}$. Then we only need to  show that $\E_M\colon =\E_{\tilde{b}_P, y} \times^P M$ is a semistable  $M$-bundle. Actually by Lemma \ref{lem-P-reduction-induby-modification-geopoint}, we have
\begin{eqnarray*}c_1^M(\E_M)&=&c_1^M(\E_{\tilde{b}_M, \mathrm{pr}_{\tilde{w}_{0}\mu}(y)})\\
&=&(\tilde{w}_{0}\mu)^{\sharp_M}-\kappa_M(\tilde{b}_M) \in \pi_{1}(M)_{\Gamma,tor}\end{eqnarray*} where the last equality holds because $[\tilde{b}_M]\in A(M, \tilde{w}_{0}\mu)$. Now it remains to show the slope $\nu_{\E_M}=0$. Let $(\E_M)_{P'_M}$ be the canonical reduction of $\E_M$ to a standard parabolic subgroup $P'_M$ of $M$. Write $P'=P'_M\cdot R_u(P)$, where $R_u(P)$ denotes the unipotent radical of $P$. Note that $P'$ is a standard parabolic subgroup of $G$ with $P'\cap M=P'_M$. Let $M'$ be the Levi component of $P'_M$. By \cite[Proposition 5.16]{F},
\[\nu_{(\E_M)_{P'_M}\times^{P'_M}M'}=\nu_{\E_M}\in X_*(A)_{\Q}.\] By Lemma \ref{lemma_reduction two parabolic}, $(\E_M)_{P'_M}$ corresponds to a reduction of $\E_{b'}$ to $P'$. Hence the semi-stability of $\E_{b'}$ implies that
\[\langle\chi, \nu_{\E_M}\rangle\leq 0, \ \forall \chi\in X^*(M'/Z_G)^+.\] On the other hand, $c_{1}^{M}(\E_M)\otimes 1 =\Av_{M}(\nu_{\E_M})=0$ implies that $\nu_{\E_M}$ is a non-negative linear combination of simple coroots in $M$. Hence
\[\langle \nu_{\E_M},\chi\rangle\geq 0, \ \forall \chi\in X^*(M'/Z_G)^+.\] It follows that $\nu_{\E_M}=0$. For the second assertion, it follows the same proof in \cite[Proposition 3.7]{Ch}.

\end{proof}







\section{ \texorpdfstring{$\Gr_{G,\mu,b}^{a} \ne \Gr_{G,\mu,b}^{wa}$}{} in HN indecomposable case}\label{section-HN-indecomp}
In this subsection, we fix $\mu \in X_{*}(T)^+$. We assume $[b]\in A(G,\mu)$ non-basic and $G$ is quasi-split unless otherwise stated. Let $M_{b}$ be the centralizer of $[\nu_b]$ which is a standard Levi-subgroup of $G$ over $F$ and we denote $\tilde{M}_{b}=w_{0}M_{b}
w_{0}^{-1}$ which is the centralizer of $[\nu_{\E_b}]$.  Let $b_{M_b}$ be the canonical reduction of $b$ to $M_b$, $b_{\tilde{M}_{b}}=w_{0}b_{M_b}\sigma(w_{0})^{-1} \in \tilde{M}_{b}(\breve{F})$.

 In order to distinguish the roots for different groups, we will write $\Delta_G$ and $\Delta_{G, 0}$ for $\Delta$ and $\Delta_0$ respectively. For any $\beta\in \Delta_G$, let $M_{\beta}$ be the standard Levi subgroup of $G$ such that $\Delta_{M_{\beta}}=\Delta_G\backslash \Gamma\beta$ and for any $\alpha\in \Delta_{G, 0}$, let $M_{\alpha}:=M_{\beta}$ for any $\beta\in \Delta_G$ such that $\beta|_A=\alpha$, $P_{\alpha}$ be the standard parabolic subgroup of $G$ with Levi-quotient $M_{\alpha}$. For each $\alpha \in \Delta_{G,0}$, we choose a representative
$\beta \in \Delta_G$ of the corresponding $\Gamma$-orbit in
$(\Delta_G)_\Gamma$ and write $h_{\alpha} \colon = (\beta^\vee)^\diamond$ which is a positive scalar multiple of $\alpha^{\vee}$.

\begin{lem}\label{Lemma-find-elements-B(M)}
    Suppose that $G$ is quasi-split. Let $[b]\in B(G, \mu^{\sharp}+\e, \mu^{\diamond})$ be a non-basic element, where $\e \in \pi_{1}(G)_{\Gamma,tor}$.  Suppose $(G, b,\mu)$ is HN-indecomposable. 
\begin{enumerate}
        \item\label{lem-minimal-non-basic-b'} There exists $[b']\in B(G)$ minimal, non-basic and $[\nu_{b'}]\le w_{0}[\nu_{b}]-w_{0}\mu^{\diamond}$ such that $\kappa_{G}([b'])=\e$.
        \item Let $[b']\in B(G)$ be minimal in item (\ref{lem-minimal-non-basic-b'}). Let $M$ be the centralizer of $w_{0}[\nu_{b'}]$ and $b'_{M}$ be a reduction of $b'$ to $M$ such that $\nu_{b'_M}=w_{0}[\nu_{b'}]$. Then there exists $[\tilde{b}_{M}] \in B(M)$ satisfying the following conditions:
        \begin{enumerate}
            \item $[\nu_{\tilde{b}_{M}}]$ is $G$-dominant and $[\nu_{b}]\le [\nu_{\tilde{b}_{M}}]$.
            \item $[\tilde{b}_{M}] \in B(M,\kappa_{M}(b'_{M})+\mu^{\sharp_M}, [\nu_{b'_M}]+\mu^{\diamond})$.
        \end{enumerate}
    \end{enumerate}
\end{lem}

\begin{proof}
\begin{enumerate}
    \item From Lemma \ref{lem_HN-indecomp}, we have
   \[ \mu^{\diamond}-[\nu_{b}]=\sum_{\alpha \in \Delta_{G,0}}c_{\alpha} h_{\alpha},
\qquad c_\alpha \ge 0,  \]where $c_{\alpha} >0$ when $\langle \alpha, [\nu_{b}]\rangle >0$. Let $\delta= w_{0}[\nu_{b}] -w_{0}\mu^{\diamond}$, after replacing $\alpha^{\vee}$ by $-w_{0}\alpha^{\vee}$, we have
   \[ \delta=\sum_{\alpha \in \Delta_{G,0}}c_{\alpha} h_{\alpha},
\qquad c_\alpha \ge 0,  \]where $c_{\alpha} >0$ when $\langle -w_{0}[\nu_{b}], \alpha \rangle >0$. From Lemma \ref{lem-coweight-kot}(\ref{lem_coroot}), there exists $\alpha_{0} \in \Delta_{G,0}$ such that $\langle -w_0[\nu_b], \alpha_{0} \rangle > 0$ and
\[
\Av_{M_{\alpha_{0}}}(\delta)
\le_{M_{\alpha_{0}}} \delta.
\]
Let $b_{M_{\alpha_{0}}}$ be the image of $b_{\tilde{M}_b}$
under the inclusion
$\tilde{M}_b \subset M_{\alpha_{0}}$. Let $\varepsilon_M \colon =
\kappa_{M_{\alpha_{0}}}(b_{M_{\alpha_{0}}})
- (w_0\mu)^{\sharp_{M_{\alpha_{0}}}}$ and $[\tilde{b}'_{M_{\alpha_{0}}}]  \in B(M_{\alpha_{0}})$ be basic such that $\kappa_{M_{\alpha_{0}}}(\tilde{b}'_{M_{\alpha_{0}}})=\varepsilon_{M}$. Then \[ [\nu_{\tilde{b}'_{M_{\alpha_{0}}}}]=\Av_{M_{\alpha_{0}}}(\delta)\] is $G$-dominant and not central in $G$ since  $c_{\alpha_0} > 0$.  Let $[\tilde{b}']\in B(G)$ be the image  of $[\tilde{b}'_{M_{\alpha_{0}}}]$ via the map $B(M_{\alpha_{0}})\to B(G)$. Then \[[\tilde{b}']\in B(G,\varepsilon, \Av_{M_{\alpha_{0}}}(\delta))\] is not basic. So we just take
$[b'] \in B(G,\varepsilon, \Av_{M_{\alpha_{0}}}(\delta))$ be minimal and non-basic.

\item Since $[b'] \in B(G)$ is minimal non-basic, $M$ is a maximal  Levi subgroup such that $\Delta_{M,0}=\Delta_{G,0}\setminus \{\alpha_{1}\}$ for some $ \alpha_{1} \in \Delta_{G,0}$ such that $\langle -w_{0}[\nu_{b'}], \alpha_{1}\rangle >0$. From Proposition \ref{prop-char-genralise-kottwitzset}, it suffices to find $v\in X_{*}(A)_{\Q}^{+}$ satisfying the following conditions:
\begin{enumerate}
    \item $[\nu_{b}]\le v$;
    \item $ w_{0}[\nu_{b'}]+\mu^{\diamond}-v \in \langle \Phi_{0,M}^{\vee}\rangle_{\Q}$;
    \item  For $\alpha \in \Delta_{M,0}$, if $\langle \alpha,v \rangle \ne 0$, we have $\langle w_{0}[\nu_{b'}]+\mu^{\diamond}-v, \tilde{\omega}_{\alpha}\rangle \ge 0$ and $\langle \lambda^{\diamond}-v, \tilde{\omega}_{\alpha}\rangle \in \Z $ for some $M$-dominant coweight $\lambda$ such that $\lambda^{\sharp_M} = \kappa_{M}(b'_{M})+\mu^{\sharp_M}$.
\end{enumerate}
We  choose $v$ from Lemma \ref{lem-coweight-kot}(\ref{lem_coweight_v}), then  $v$ satisfies the conditions (a), (b). Now it remains to verify the condition (c). For $\alpha \in \Delta_{M,0}$ and $\langle v, \alpha\rangle \ne 0$, from Lemma \ref{lem-coweight-kot}(\ref{lem_coweight_v})\ref{lem_v_i}, we have $\langle v-[\nu_{b}], \tilde{\omega}_{\alpha} \rangle =0$. Since $[\nu_{b}]\le w_{0}[\nu_{b'}]+\mu^{\diamond}$, we have 
$\langle w_{0}[\nu_{b'}]+\mu^{\diamond}-v, \tilde{\omega}_{\alpha}\rangle \ge 0$. Moreover, 
 we have $\langle [\nu_{b}],\alpha \rangle \ge \langle v,\alpha \rangle >0$. As $[b]\in B(G,\mu^{\sharp}+\varepsilon, \mu^{\diamond}+[\nu_{b'}])$, from Proposition \ref{prop-char-genralise-kottwitzset}, we have $\langle \lambda_{1}^{\diamond}-[\nu_{b}], \tilde{\omega}_{\alpha}\rangle \in \Z$ for some $G$-dominant coweight $\lambda_1$ such that $\lambda_{1}^{\sharp_G}=\mu^{\sharp}+\varepsilon$.  Then $\lambda^{\sharp_G}=\lambda_{1}^{\sharp_G}$, and so we have
 \begin{align*}
     \langle \lambda^{\diamond}-v, \tilde{\omega}_{\alpha}\rangle &=\langle \lambda^{\diamond} -\lambda_{1}^{\diamond}, \tilde{\omega}_{\alpha}\rangle \mod \Z   \\
     &=\langle \lambda -\lambda_{1}, \tilde{\omega}_{\alpha}\rangle \mod \Z  \\
     &=0 \mod \Z
 \end{align*}\end{enumerate}\end{proof}
 
\begin{lem}\label{lem-coweight-kot}
Keep the notations in Lemma \ref{Lemma-find-elements-B(M)} above.
\begin{enumerate}
    \item\label{lem_coroot} There exists $\alpha_{0}\in \Delta_{G,0}$ such that $\langle  -w_{0}[\nu_{b}],\alpha_{0}\rangle >0$ and \[ \delta -\Av_{{M_{\alpha_{0}}}}(\delta) \in \Q_{\ge 0} 
      \Delta_{M_{\alpha_0}}^{\vee}.\]
    \item\label{lem_coweight_v} There exists $v \in X_{*}(A)_{Q}^{+}$ such that
    \begin{enumerate}[label=(\roman*)]
        \item\label{lem_v_i} For $\alpha \in \Delta_{M,0}$, we have $\langle v- [\nu_{b}], \tilde{\omega}_{\alpha}\rangle \ge 0 $ and $\langle v- [\nu_{b}], \tilde{\omega}_{\alpha}\rangle \langle v,\alpha \rangle =0 $
        \item\label{lem_v_ii} 
        For $\alpha \in \Delta_{G,0} \backslash \Delta_{M,0}$, we have $\langle v,\tilde{\omega}_{\alpha}\rangle =\langle w_{0}[\nu_{b'}]+\mu^{\diamond} ,\tilde{\omega}_{\alpha}\rangle $
         \item $\Av_{G}(\mu^{\diamond})=\Av_{G}(v)$.
    \end{enumerate}
\end{enumerate}

\end{lem}

\begin{proof}
\begin{enumerate}
    \item For any $\alpha \in \Delta_{G,0}$, we have $\delta -\mathrm{Av}_{M_{\alpha}}(\delta) \in \Q \Delta_{M_{\alpha}}^{\vee}$. Let $\rho^{\vee}=\Sigma_{\beta \in \Phi_{G}^{+}} \frac{1}{2} \beta^{\vee}$ and we let
    $ \rho_{\alpha}=\langle \rho^{\vee},\tilde{\omega}_{\alpha}\rangle $ for $\alpha \in \Delta_{G,0}$.
Let $I=\Delta_{G,0}\backslash \Delta_{\tilde{M}_{b},0}$ and we choose $\alpha_{0} \in I$ such that \[  \frac{c_{\alpha_{0}}}{\rho_{\alpha_{0}}}=\mathrm{min}_{\alpha \in I}\frac{c_{\alpha}}{\rho_{\alpha}} .\] 
As $\rho^{\vee}$ is $G$-dominant, we have $\Av_{M_\alpha} (\rho^{\vee})\le \rho^{\vee}$ for $\alpha \in \Delta_{G,0}$ from Lemma \ref{lem-average-coweight}. 
 Then for $\alpha \in  I$, we have
\begin{align*}
    \langle \delta -\Av_{M_{\alpha_{0}}}(\delta),\tilde{\omega}_{\alpha} \rangle & = \langle \delta -\frac{c_{\alpha_{0}}}{\rho_{\alpha_{0}}}\Av_{M_{\alpha_{0}}}(\rho^{\vee}) ,\tilde{\omega}_{\alpha}\rangle \\ & \ge \langle \delta -\frac{c_{\alpha_{0}}}{\rho_{\alpha_{0}}}\rho^{\vee},\tilde{\omega}_{\alpha}\rangle \ge 0
\end{align*}
Then we have 
\[ \delta -\Av_{M_{\alpha_0}}(\delta) = \sum_{\alpha \in \Delta_{G,0} \backslash \{\alpha_0 \} } n_{\alpha} h_{\alpha}     \] with $n_{\alpha}\ge 0$ for $\alpha \in I\backslash \{\alpha_0 \}$. As $\delta=w_{0}[\nu_{b}]-w_{0}\mu^{\diamond}$ is $\tilde{M}_{b}$-dominant, $ \delta -\Av_{M_{\alpha_0}}(\delta)$ is also $\tilde{M}_{b}$-dominant since $\tilde{M}_{b} \subset M_{\alpha_0}$. By Lemma \ref{lem-average-coweight},  we have 
\begin{align*}
    \delta -\Av_{M_{\alpha_0}}(\delta) &\ge \Av_{\tilde{M}_{b}}( \delta -\Av_{M_{\alpha_0}}(\delta))\\ &= \Av_{\tilde{M}_{b}}(\sum_{\alpha} n_{\alpha} h_{\alpha})
\end{align*}Then for $\alpha \in \Delta_{\tilde{M}_{b},0}$, we have 
\begin{align*}
     \langle  \delta -\Av_{M_{\alpha_0}}(\delta), \tilde{\omega}_{\alpha}  \rangle  & \ge \langle \sum_{\alpha}n_{\alpha}\Av_{\tilde{M}_{b}}(h_{\alpha}), \tilde{\omega}_{\alpha}\rangle \\ &\ge 0 .
\end{align*}
 \item Since $M$ is a maximal standard Levi subgroup of $G$, we may write $\Delta_{G,0}\setminus\Delta_{M,0}=\{\alpha_1\}$. The construction of $v$ uses the Langlands retraction first studied in \cite[$\S$4]{La}. Let $u \in X_{*}(A)_{\Q}$ such that:
     \[ u=[\nu_{b}]+ c_{1} h_{\alpha_1} \]
     where $c_{1}=\langle  w_{0}[\nu_{b'}]+\mu^{\diamond}-[\nu_{b}],\tilde{\omega}_{\alpha_{1}}\rangle$. 
Then we have 
\[  [\nu_{b}] \le u \le_{M} w_{0}[\nu_{b'}]+\mu^{\diamond} .\]
  Following \cite[Appendix B]{DG15}, we define the Langlands retraction \[ \mathfrak{L}_{G}: X_{*}(A)_{\Q} \to X_{*}(A)_{\Q}^+\]such that, for $\lambda \in X_{*}(A)_{\Q}$, we have $\lambda \le \mathfrak{L}_{G}(\lambda) \in X_{*}(A)_{\Q}^+$ and $ \mathfrak{L}_{G}(\lambda)\le \lambda'$ for any $\lambda' \in X_{*}(A)_{\Q}^+$ satisfying $\lambda \le \lambda'$. 
     Let $v=\mathfrak{L}_{G}(u)$ and then we have \[[\nu_{b}]\le u  \le v ,\]so $v$ satisfies the first part of condition \ref{lem_v_i} and condition (iii). By \cite[Lemma B.1.4]{DG15}, we have  $\langle  v-u,\tilde{\omega}_{\alpha}\rangle \langle v, \alpha\rangle=0$. Then $v$ satisfies the second part of condition \ref{lem_v_i} since $\langle  v-u,\tilde{\omega}_{\alpha}\rangle=\langle  v-[\nu_{b}],\tilde{\omega}_{\alpha}\rangle $ for $\alpha \in \Delta_{M,0}$. It remains to verify condition \ref{lem_v_ii}. If $c_1=0$, then
$v=u=[\nu_b]$ and the assertion is clear.
If $c_1>0$, $\langle v,\alpha_1\rangle>0$, and then 
     $\langle v, \tilde{\omega}_{\alpha_1}\rangle=\langle u,\tilde{\omega}_{\alpha_1}\rangle=\langle w_{0}[\nu_{b'}]+\mu^{\diamond}, \tilde{\omega}_{\alpha_1}\rangle $ by \cite[Lemma B.1.4]{DG15}. \end{enumerate}\end{proof}

\begin{prop}\label{prop_minimal_Mb'-modification}
    Suppose $G$ is quasi-split. Let $[b]\in B(G, \mu^{\sharp}+\e, \mu^{\diamond})$ be a non-basic element, where $\e \in \pi_{1}(G)_{\Gamma,tor}$.  Suppose that $(G,b,\mu)$ is HN-indecomposable. Then there exist minimal non-basic $[b']\in B(G)$, $[b_{M}]\in B(M)$ and $y\in \Gr_{G,\mu^{-1},b'}^{[b]}(C)$ satisfying the following conditions:
    \begin{enumerate}
    \item $M$ is the centralizer of $w_{0}[\nu_{b'}]$,
        \item $[b]$ is an extension of $[b_{M}]\in B(M)$, $[\nu_{b}]\le [\nu_{b_{M}}]$ and $ [\nu_{b_{M}}]$ is $G$-dominant,
        \item $\pr_{\mu_{M}^{-1}}(y) \in \Gr_{M,\mu_{M}^{-1}, b'_{M}}^{[b_{M}]}(C)$ where $b'_{M}$ is the canonical reduction of $b'$ to $M$.
    \end{enumerate}
    
\end{prop}

\begin{proof}
    From Lemma \ref{Lemma-find-elements-B(M)}, we can find $[\tilde{b}_{M}] \in B(M)$ such that $[\nu_{b}]\le [\nu_{\tilde{b}_{M}}]$, $[\nu_{\tilde{b}_M}]$ is $G$-dominant and $\Gr_{M,\mu_{M}^{-1},b'_{M}}^{[\tilde{b}_{M}]}\ne \emptyset$.  When $[\tilde{b}_{M}]\in B(M)$ is basic, from Lemma \ref{lem-parabolic-newton-strata}(3), we just take $[b_{M}]=[\tilde{b}_{M}]$ and this follows from Proposition \ref{prop:modification M to G}. When $[\tilde{b}_{M}]\in B(M)$ is not basic, let $M'$ be the centralizer of $[\nu_{\tilde{b}_M}]$ in $M$. Then $M'$ is a standard Levi subgroup of $G$ and we can find a reduction $\tilde{b}_{M'}$ of $\tilde{b}_{M}$ to $M'$. Let $P'$ be a standard parabolic subgroup of $G$ with Levi quotient $M'$, then $P'\cap M$ is a standard parabolic subgroup of $M$. As $[\nu_{b}]\le [\nu_{\tilde{b}_{M'}}]$, $\E_{b}$ has a $P'$-reduction $\E_{b,P'}$ such that $\E_{b,P'}\times^{P'} M' \simeq \E_{\tilde{b}_{M'}}$. From Lemma \ref{lemma_reduction two parabolic}, $\E_{b}$ has a $P$-reduction $\E_{b,P}$ together with a $P'\cap M$-reduction $(\E_{b,P}\times^{P} M)_{P'\cap M}$ of $\E_{b,P}\times^{P} M$ such that $(\E_{b,P}\times^{P} M)_{P'\cap M} \times^{P'\cap M} M' \simeq \E_{\tilde{b}_{M'}}$. Let $[b_{M}] \in B(M)$ such that $\E_{b_{M}} \simeq \E_{b,P} \times^{P} M$. Then by \cite[Corollary 2.9]{Ch}, we have 
        $[\nu_{b_M}] \le_{M} [\nu_{\tilde{b}_M}] $ and $\kappa_{M}([b_M])=\kappa_{M}([\tilde{b}_M])$. So $\Gr_{M,\mu_{M}^{-1},b'_{M}}^{[b_{M}]}\ne \emptyset$ by Remark \ref{rmk-property-newton-strata} and $[\nu_{b_{M}}]$ is $G$-dominant. Applying \cite[Corollary 2.9]{Ch} again, we have $[\nu_{b}]\le [\nu_{b_{M}}]$. And the existence of $y \in \Gr_{G,\mu^{-1},b'}^{[b]}(C)$ follows from Proposition \ref{prop:modification M to G}.

\end{proof}

Now, we prove the final proposition we will need.

\begin{prop}\label{Prop_not basic}
     Suppose $G$ is quasi-split. Let $[b]\in B(G, \mu^{\sharp}+\e, \mu^{\diamond})$  be a non-basic element where $\e\in \pi_{1}(G)_{\Gamma,tor}$. Suppose $(G, b,\mu)$ is HN-indecomposable, then there exists a minimal non-basic $[b']$  such that $\Gr_{G,\mu,b}^{[b']}\cap \Gr_{G,\mu,b}^{wa} \ne \emptyset$ and hence $\Gr_{G,\mu,b}^{a} \ne \Gr_{G,\mu,b}^{wa}$.

\end{prop}

\begin{proof}
We may assume $G^{\ad}$ is $F$-simple. By Proposition \ref{prop_minimal_Mb'-modification}, we can find some  $[b'] \in B(G)$ minimal such that $\Gr_{G,\mu^{-1},b'}^{[b]} \ne \emptyset $ and some $y \in \Gr_{G,\mu^{-1},b'}^{[b]}(C)$ satisfying the conditions in Proposition \ref{prop_minimal_Mb'-modification}. Consider the two period maps:
\[\begin{tikzcd}
                            & {\Sht(G,b,b',\mu)_{\infty}(C)} \arrow[rd, "\pi_2"] \arrow[ld, "\pi_1"'] &                        \\
{\Gr_{G,\mu^{-1},b'}^{[b]}(C)} &                                                                      & {\Gr_{G,\mu,b}^{[b']}(C)}
\end{tikzcd}\]where $\Sht(G,b,b',\mu)_{\infty}$ is the moduli space of $p$-adic Shtukas with infinite level structure introduced in \cite{Ima}. Taking $x\in \pi_{2}(\pi_{1}^{-1}(y))$. If $x \in \Gr_{G,\mu,b}^{wa}(C)$ and we are done. Otherwise, 
by Proposition \ref{prop_wa}, there exists a
standard maximal parabolic subgroup $Q$, a reduction $b_{M_Q}$ of $b$ to $M_Q$ and $\chi \in X^{*}(Q/Z_{G})$ such that $\deg \chi_{*}(\E_{b,x})_{Q}>0
$ where $(\E_{b,x})_{Q}$ is the $Q$-reduction induced by the $Q$-reduction $\E_{b_{M_Q}} \times^{M_Q} Q$. Consider the vector: 
\begin{align*}
v: X^*(Q) & \longrightarrow \Z \\
\chi & \longmapsto \deg  \chi_* (\E_{b,x})_{Q},
\end{align*}
by Theorem \ref{thm-Schi}, $v\le \nu_{\E_{b'}}$ and hence $v=\nu_{\E_{b'}}$ since $\nu_{\E_{b'}}\in \mathcal{N}_{G}\backslash \{0\}$ is minimal. Then $(\E_{b,x})_{Q}$ is the HN reduction by Theorem \ref{thm-Schi} since $Q$ is a standard maximal parabolic subgroup. 

Let $P=Q$ and $M=M_{Q}$. Let $b'_{M} \in M(\breve{F})$ be a reduction of $b'$ such that $\nu_{b'_M}$ is $G$-antidominant and $M$-central. By the uniqueness of HN-reduction, they are precisely those in Proposition \ref{prop_minimal_Mb'-modification}. We claim that $[b_{M_Q}]=[b_{M}]\in B(M)$, where $[b_M]$ is as in  Proposition \ref{prop_minimal_Mb'-modification}. Indeed, let $f_{y}\colon \E_{b'}\dashr \E_{b}$ be a modification corresponding to $y$ and $x=\pi_{2}(f_{y}^{-1})$. Let $b'_{P} \in P(\breve{F})$ be the image of $b'_{M}$ via the inclusion $M\subset P$. By Lemma \ref{lem-reduction-parobolic-bundle}, the canonical HN-reduction $\E_{b'_P}$ of $\E_{b'}$ induces a unique $P$-reduction $\E_{b,Q}$ of $\E_b$ via $f_{y}$ and hence $[b_{M_Q}]=[b_{M}]\in B(M)$ from Proposition \ref{prop_minimal_Mb'-modification}. Then we know $[\nu_{b_M}]$ is $G$-dominant. And we may assume $b_{M_Q}=b_{M}$. Let $b_{P}\in P(\breve{F})$ be the image of $b_{M}$ via $M\subset P$. For $\gamma \in \Aut(\E_{b})$ such that $\gamma(x) \notin \Gr_{G,\mu,b}^{wa}(C) $, from the same analysis above,  we have a reduction $b_{M}^{\gamma} $ of $b$ to $M$ such that the $P$-reduction $\E_{b_{P}^{\gamma}}$ induces the HN reduction $(\E_{b,\gamma (x)})_{P}=\E_{b'_P}$ where $b_P^\gamma\in P(\breve F)$ is the image of $b_M^\gamma\in M(\breve F)$.

As the HN-reduction  $\E_{b'_P}$ of $\E_{b'}$ induces the $P$-reduction $\E_{b_{P}}$ via $f_{y}$, 
the HN-reduction  $\E_{b'_P}$ of $\E_{b'}$ induces the $P$-reduction $\gamma(\E_{b_{P}})$ via $\gamma \circ f_{y}$. By Lemma \ref{lem-reduction-parobolic-bundle} and the uniqueness of HN-reduction $\E_{b'_{P}}$ of $\E_{b'}$, we have  $\gamma(\E_{b_P})=\E_{b_{P}^{\gamma}}$ which means $\gamma \in  G_{b}(F)\Aut(\E_{b_P})$. From Lemma \ref{lem-automorphism-group}, we can take  $\gamma \notin G_{b}(F)\Aut(\E_{b_P})$ and then we get a contradiction.\end{proof}

\begin{lem}\label{lem-automorphism-group}
Let $G$ be quasi-split and $G^{\ad}$ is $F$-simple and $M$ a proper standard Levi-subgroup of $G$. Let $[b]\in B(G)$ be non-basic and $b_{M}$ be a reduction of $b$ such that $[\nu_{b_M}]$ is $G$-dominant. Let $b_{P}\in P(\breve{F})$ be the image of $b_{M}$. Then $\Aut(\E_{b})/\Aut(\E_{b_P})\ne G_{b}(F)/P_{b}(F)$.
\end{lem}

\begin{proof}
Let $\tilde{P}_{b}(F)=\Aut(\E_{b_P})$. We consider the $X$-group scheme:
 \[\mathcal{Q}_{b_{M}}:=\E_{b_M} \times^M P \]where $M$ acts on $P$ by conjugation.
 Then $\tilde{P}_{b}(F)=\mathcal{Q}_{b_{M}}(X) \subset \tilde{G}_{b}(F)$. For $\lambda \in \Q_{\ge 0}$, let $\tilde{P}_{b}^{\ge \lambda}(F)=\tilde{G}_{b}^{\ge \lambda}(F) \cap \tilde{P}_{b}(F)$ and $\tilde{P}_{b}^{> \lambda}(F)=\bigcup_{\lambda'>\lambda}\tilde{P}_{b}^{\ge \lambda'}(F) $. Then $\tilde{P}_{b}(F)$ admits a filtration $(\tilde{P}_{b}^{\ge \lambda}(F))_{\lambda \ge 0}$ with $\tilde{P}_{b}(F)=\tilde{P}^{\ge 0}_{b}(F)$ and 
 \[\tilde{P}_{b}^{\ge 0}(F)/\tilde{P}_{b}^{>0}(F) \simeq P_{b}(F) .  \]Since  $[\nu_{b}]=[\nu_{b_M}]$, we have $\tilde{P}_{b}^{>0}(F)=\tilde{M}_{b_M}^{>0}(F)$. Then we have an exact sequence of groups 
\[  1\to \tilde{M}_{b_M}^{>0}(F) \to \tilde{P}_{b}^{\ge 0}(F) \to P_{b}(F) \to 1 .  \]
It suffices to prove $\tilde{G}_{b}^{>0} \ne \tilde{M}_{b_M}^{>0}$. It follows from that $\langle  [\nu_{b}], 2\rho_{G}-2\rho_{M}\rangle \ne 0$ since $G^{\ad}$ is $F$-simple where  $\langle  [\nu_{b}], 2\rho_{G}\rangle $(resp. $\langle  [\nu_{b}], 2\rho_{M}\rangle$) is 
 the $\ell$-cohomological dimension of $\tilde{G}_{b}^{>0}$(resp.  $\tilde{M}_{b_M}^{>0}$). \end{proof}

\section{Proof of the Main Theorem}\label{section-maintheorem}
Now we state the main results of this article. We first state the main result in the quasi-split case.
Suppose $G$ is quasi-split and $[b]\in A(G, \mu)$. Recall that by Remark \ref{AGmu}, we may assume $[b]\in B(G, \mu^{\sharp}+\e, \mu^{\diamond})$ for some $\e\in \pi_1(G)_{\Gamma, tor}$. From Lemma  \ref{lem-HN-decomp} and Lemma \ref{lem_levi_oppo} in the following,  there exists a unique standard Levi subgroup $M$ of $G$  containing $M_b$ with a reduction $b_{M}$ of $b$ to $M$ such that $(M, b_M, \mu)$ is HN-indecomposable and $\e$ is in the image of the injective map $\pi_1(M)_{\Gamma, tor}\rightarrow \pi_1(G)_{\Gamma, tor}$. So we may consider $\e$ as an element in $\pi_1(M)_{\Gamma, tor}$. In the following, we sometimes identify $b_{M}$ with $b$.

\begin{lem}[{\cite[Lemma 4.4]{Ch}}]\label{lem_levi_oppo}
Suppose $M$ is a standard Levi subgroup of $H$ defined over $F$.  Let $\dot w_0\in G(\breve F)$ be a representative of $w_0$. Then the map
\[\begin{split} M(\breve F)&\simeq (w_0Mw_0^{-1})(\breve F)\\ g &\mapsto \dot w_0 g\sigma(\dot w_0)^{-1} \end{split}\] induces the bijections \[\begin{split}B(M)&\simeq B(w_0 Mw_0^{-1}),\\ B(M)_{basic}&\simeq B(w_0 Mw_0^{-1})_{basic},\\ B(M, \mu)&\simeq B(w_0Mw_0^{-1}, \tilde{w}_0\mu),\\ B(M, \mu^{\sharp}+\e, \mu^{\diamond})&\simeq B(w_0Mw_0^{-1}, (\tilde{w}_0\mu)^\sharp+w_0\e, (\tilde{w}_0\mu)^{\diamond}),\end{split}\] where $\tilde{w}_0\mu:=(w_0\mu)_{w_0Mw_0^{-1}-dom}$ is the $w_0Mw_0^{-1}$-dominant representative of $w_0\mu$ in its $W_{w_0Mw_0^{-1}}$-orbit. Moreover $B(M, \mu^{\sharp}+\e, \mu^{\diamond})$ is fully HN-decomposable if and only if so is 
\[B(w_0Mw_0^{-1}, (\tilde{w}_0\mu)^\sharp+w_0\e, (\tilde{w}_0\mu)^{\diamond}).\]
\end{lem}

Then we get the main result.

\begin{thm}\label{theo_main} Suppose $G$ is quasi-split and $\mu \in X_{*}(T)^+$. Let $[b]\in B(G)$ such that
$[b] \in B(G, \mu^{\sharp}+\e, \mu^{\diamond})$. Suppose $M$ is the standard Levi subgroup of $G$ such that $(M, b,\mu)$ is Hodge-Newton-indecomposable. Then the equality $\Gr_{G,\mu, b}^{wa}=\Gr_{G,\mu, b}^{a}$ holds if and only if  $B(M,\mu^{\sharp}+\e, \mu^{\diamond})$ is fully Hodge-Newton-decomposable and $[b]$ is basic in $B(M)$.

In particular, for $[b]\in B(G, \mu)$, the equality $\Gr_{G,\mu, b}^{wa}=\Gr_{G,\mu, b}^{a}$ holds if and only if the pair $(M, \mu)$ is fully Hodge-Newton-decomposable and $[b]$ is basic in $B(M)$.
\end{thm}

\begin{proof}For the sufficiency, suppose $B(M, \mu^{\sharp}+\e, \mu^{\diamond})$ is fully HN-decomposable and $[b_M]$ is basic in $B(M)$. Then $B(\tilde{M}, (\tilde{w}_0\mu)^\sharp+w_0\e, (\tilde{w}_0\mu)^{\diamond})$ is fully HN-decomposable and $[\tilde{b}_M]$ is basic in $B(\tilde{M})$ with $\tilde{M}=w_0Mw_0^{-1}$ and $\tilde{b}_M=w_0b_M\sigma(w_0)^{-1}$ by  Lemma \ref{lem_levi_oppo}. Then $\Gr_{\tilde{M},\tilde w_0\mu, \tilde{b}_M}^a = \Gr_{\tilde{M},\tilde w_0\mu, \tilde{b}_M}^{wa}$ by \cite[Theorem 6.18]{Sh} (or \cite[Proposition 6.8]{NV}). The result follows from Proposition \ref{Prop_preimage_a and wa}.

For the necessity, if $b_M$ is not basic in $M$ or $B(M, \mu^{\sharp}+\e, \mu^{\diamond})$ is not fully HN-decomposable, it's equivalent to say that $\tilde{b}_M$ is not basic in $\tilde{M}$ or $B(\tilde{M}, (\tilde{w}_0\mu)^\sharp+w_0\e, (\tilde{w}_0\mu)^{\diamond})$ is not fully HN-decomposable, then after applying Proposition \ref{Prop_not basic} (in the first case) or \cite{Sh} to the triple $(\tilde{M}, \tilde{b}_M ,\tilde w_0\mu)$, we get $\Gr_{\tilde{M},\tilde w_0\mu, \tilde{b}_M}^a\neq\Gr_{\tilde{M},\tilde w_0\mu, \tilde{b}_M }^{wa}$. And $\Gr_{G, \mu, b}^{wa}\ne \Gr_{G,\mu, b}^{a}$ follows again by Proposition \ref{Prop_preimage_a and wa}.
 \end{proof}

 \begin{rmk}
    In fact, we can assume $[b]\in A_{Z}(G,\mu)$. By  Remark \ref{rmk-properties-wa}(3) and Remark \ref{rmk-property-newton-strata}, we can reduce to the case when $G$ is adjoint and $[b]\in A(G,\mu)$.
\end{rmk}

When $G$ is not quasi-split, we have a similar description.

\begin{thm}\label{theo_main_general}Suppose $\mu \in X_{*}(T)^{+}$ and $[b]\in B(G, \mu)$. Then there is a Levi subgroup  $M$ of $G$ with a reduction $b_M$ of $b$ to $M$ such that  $[b_M]\in B(M, \mu)$ and $(M, b_M,\mu)$ is HN-indecomposable. 
And the equality $\Gr_{G,\mu, b}^{wa}=\Gr_{G,\mu, b}^{a}$ holds if and only if the pair  $(M, \mu)$ is fully HN-decomposable and $[b_M]$ is basic in $B(M)$.

\end{thm}

\begin{proof}
By Remark \ref{rmk-properties-wa}(3) and Remark \ref{rmk-property-newton-strata}, we may assume that $G$ is adjoint. Then $G=H_{b^*}$ is an extended pure inner form of $H$, where $[b^*]\in B(H)_{basic}$. Let $[b^{H}] \in B(H)$ be the image of $[b]$ via the natural bijection $B(G)\simeq B(H)$.  If the triple $(G,b,\mu)$ is HN-indecomposable, we take $M=G$, and it follows from Proposition \ref{Prop_not basic} and \cite[Theorem 6.1]{CFS}, \cite[Theorem 6.18]{Sh}(or \cite[Proposition 6.8]{NV}). 
If the triple $(G,b,\mu)$ is HN-decomposable,  there exists a standard Levi subgroup $M^{H}$ of $H$ with a reduction $b_{M}^{H}$ of $b^{H}$ to $M^{H}$ such that $(M^{H},b_{M}^{H}, \mu) $ is HN-indecomposable. Let $\e_{M^H}=\kappa_{M^{H}}([b_{M}^{H}])-\mu^{\sharp_M}$. 
Then $\e_{M^H} \in \pi_{1}(M^{H})_{\Gamma,tor}$ and it maps to $\kappa_{G}(b^{*})$. Then $M^{H}$ transfers to a proper Levi-subgroup $M$ of $G$ by Lemma \ref{lem-basic-reduction}. We thus obtain a reduction $b_M$ of $b$ to $M$ such that  $[b_M]\in B(M, \mu)$ and $(M, b_M, \mu)$ is HN-indecomposable. The second assertion follows from Theorem \ref{theo_main}.

\end{proof}

\begin{lem}\label{lem-basic-reduction}
  Assume $G$ is adjoint.  Let $[b] \in B(G)$ be basic and let $\varepsilon \in \pi_{1}(G)_{\Gamma,tor}$ be the element corresponding to $[b]$ under the canonical bijection  \[\pi_{1}(G)_{\Gamma, tor} \simeq B(G)_{basic}.\] Let $M$ be a proper Levi subgroup of $G$ over $F$ and $\e$ is in the image of $\pi_{1}(M)_{\Gamma, tor} \to \pi_{1}(G)_{\Gamma,tor}$. Then $M$ can transfer to a proper Levi subgroup of $G_{b}$.
\end{lem}

\begin{proof}
    It follows from \cite[Page 259]{CFS}.
\end{proof}

\begin{rmk}
    In fact, as the triple $(G,b,\mu')$
is also HN-decomposable when $\mu'\le \mu \in X_{*}(T)^{+}$ and $[b]\in B(G,\mu')$, we can deduce that the bounded version also holds, which is to say $\Gr_{G,\le \mu,b}^{a} =\Gr_{G,\le \mu,b}^{wa} $ is equivalent to $\Gr_{G, \mu,b}^{a} =\Gr_{G, \mu,b}^{wa} $ by Theorems \ref{theo_main} and \ref{theo_main_general}.
\end{rmk}

\section*{Acknowledgements}I am grateful to my advisor, Xu Shen, for his constant encouragement and guidance. I would like to thank Miaofen Chen for helpful discussions. I am grateful to Miaofen Chen for kindly pointing out to me that the non-quasi-split case requires special care, which gave me the opportunity to treat this case more carefully.

\section*{AI disclosure}An early draft of this paper was completed in December 2025; the proof given there actually covered only the quasi-split case. After Miaofen Chen kindly pointed out to the author that the non-quasi-split case requires special care, the author revised the paper in 2026 to treat this case and AI was used during this revision. The main mathematical contribution of AI is the proof of Lemma \ref{lem-coweight-kot}, a key combinatorial lemma used in the proof of Lemma \ref{Lemma-find-elements-B(M)}. Apart from this, AI was used to find some examples, to correct grammar, to polish the language and to assist with the literature search. Before posting, the author also used AI to check the mathematical content for clarity and correctness. The author takes full responsibility for the entire paper.
\bibliographystyle{amsalpha}

\end{document}